\documentclass[a4paper,11pt]{article}
\pdfoutput=1
\usepackage[margin=25mm]{geometry}
\usepackage[T1]{fontenc}
\usepackage{lmodern}
\usepackage{amsmath,amssymb,amsthm,mathtools,graphicx,booktabs,array,xcolor}
\usepackage{cite}
\definecolor{link}{HTML}{1F3B73}
\usepackage[unicode,colorlinks,linkcolor=link,citecolor=link,urlcolor=link]{hyperref}
\hypersetup{pdftitle={Optimal consumption and trading with CRRA utility and proportional costs on two stocks},pdfauthor={Junkee Jeon, Takwon Kim, Jehan Oh}}
\newtheorem{theorem}{Theorem}[section]
\newtheorem{lemma}[theorem]{Lemma}
\newtheorem{proposition}[theorem]{Proposition}

\theoremstyle{definition}

\newcommand{\R}{\mathbb R}
\newcommand{\E}{\mathbb E}
\newcommand{\Prob}{\mathbb P}
\newcommand{\QQ}{\mathbb Q}
\newcommand{\1}{\mathbf 1}
\newcommand{\D}{\mathcal D}
\newcommand{\N}{\mathcal N}
\newcommand{\Ssol}{\mathcal S}
\newcommand{\F}{\mathcal F}
\newcommand{\A}{\mathcal A}
\newcommand{\B}{\mathcal B}
\newcommand{\LL}{\mathcal L}

\newcommand{\dd}{\,\mathrm d}
\newcommand{\eps}{\varepsilon}
\newcommand{\diag}{\operatorname{diag}}
\newcommand{\tr}{\operatorname{tr}}
\newcommand{\inter}{\operatorname{int}}
\newcommand{\loc}{\mathrm{loc}}
\newcommand{\sgn}{\operatorname{sgn}}

\newcommand{\UU}{\widetilde U}

\allowdisplaybreaks[2]
\numberwithin{equation}{section}
\title{\vspace{-12mm}\textbf{Optimal consumption and trading with CRRA utility\\and proportional costs on two stocks}}
\author{Junkee Jeon\thanks{Department of Applied Mathematics, Kyung Hee University, Republic of Korea (\texttt{junkeejeon@khu.ac.kr}).}
\and Takwon Kim\thanks{School of Mathematics, Statistics and Data Science, Sungshin Women's University, Republic of Korea (\texttt{takwon@sungshin.ac.kr}).}
\and Jehan Oh\thanks{Department of Mathematics, Kyungpook National University, Republic of Korea (\texttt{jehan.oh@knu.ac.kr}).}}
\date{\vspace{-6mm}}
\begin{document}
\maketitle

\begin{abstract}
We study the optimal consumption and investment problem over an infinite horizon when two correlated stocks carry proportional transaction costs. The Bellman equation is a variational inequality with four gradient constraints. We reduce it to a free boundary problem in the plane for a convex function whose gradient is confined to the rectangle of bid and ask prices, with four trading thresholds as free boundaries. Without assuming differentiability of the value function, we prove that the problem is well posed under a sharp discount condition, that an optimal plan exists and is unique, and that every pair of supporting prices selects a unique portfolio in the closed no-trade region. When the normalized positions stay away from zero, the reduced equation is uniformly elliptic. Then a shadow price market supports the optimal plan, the thresholds are globally Lipschitz and the value function has locally Lipschitz second derivatives, which is the optimal regularity. Arcs of the free boundary with a single active constraint are analytic. At a vertex of the no-trade region, where two constraints are active, the cubic rescaling of this function converges to a sum of two one dimensional cubics, and the thresholds have H\"older continuous derivatives if both cubic coefficients are positive. Both hypotheses hold for arbitrary unequal spreads in an explicit family of markets, where a Brownian stopping test and a polynomial check in exact integer arithmetic give the positivity. Numerical solutions quantify how a change in one spread affects both trading decisions and welfare.
\end{abstract}

\noindent\textbf{Key words.} proportional transaction costs, portfolio choice, singular control, free boundaries, shadow prices

\noindent\textbf{MSC codes.} 91G10, 93E20, 35R35, 49L25

\section{Introduction}\label{intro}
\begin{figure}[t]
\centering
\includegraphics[width=\linewidth]{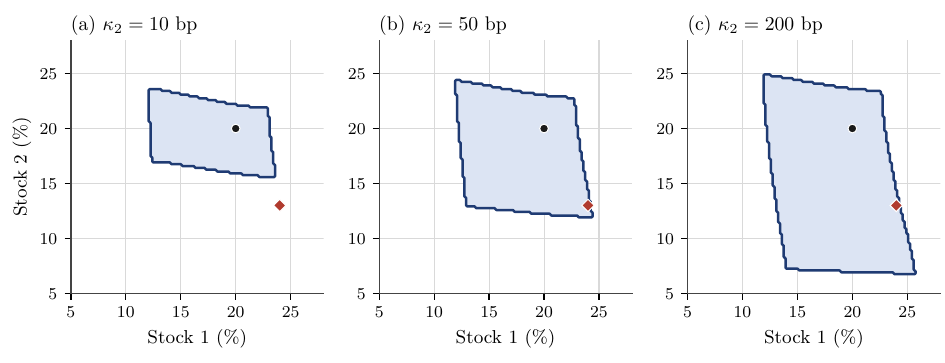}
\caption{Joint inaction as the cost of stock 2 changes. The shaded set contains the portfolios at which the agent does not trade, the dot is the frictionless target and the diamond marks the portfolio $(24\%,13\%)$. The half spread of stock 1 is 50 bp, the correlation is $\theta=0.2$, and $\kappa_2$ is the half spread of stock 2. Fractions are relative to reference wealth. The outlines separate adjacent hold and trade nodes on the grid with $N=600$ and $1/\Delta=48$ of Section~\ref{welfare}.}
\label{spreads}
\end{figure}

In this paper, we study the optimal consumption and investment problem of an infinitely lived economic agent who finances consumption from a bank account and two correlated stocks, each of which carries a proportional transaction cost. With one costly stock, Davis and Norman \cite{DN90} and Shreve and Soner \cite{SS94} show that the agent keeps the risky position in an interval and trades only at its endpoints. With two costly stocks, each stock has a lower and an upper holding threshold, expressed as a function of the other holding. If the agent is already long the second stock, the holding of the first stock at which a sale begins depends on the second holding, even when the second stock is not traded. At a portfolio that calls for trades in both stocks, the two rules must also specify a single destination. Treating each asset as a separate one dimensional transaction problem leaves these questions open. Figure~\ref{spreads} shows the resulting sets of joint inaction in a calibrated example and how they change with the cost of one stock.

The Bellman equation of this problem is a degenerate elliptic variational inequality in three variables with four gradient constraints, one for each direction of trade in each stock. Homogeneity reduces it to a free boundary problem in the plane. At a given utility level we write $u(y_1,y_2)$ for the cash needed to attain it with the stock holdings $y_1$ and $y_2$. The function $u$ is convex. Purchasing a dollar of stock $i$ reduces cash by the ask, so the marginal cash savings $-u_i$ must lie between the bid and the ask on this level. That is, the gradient of $u$ is confined to a rectangle. Where both marginal prices are strictly inside their spreads, the agent does not trade and $u$ solves a quasilinear equation of second order. The four trading thresholds are the free boundaries. On a single contact arc one marginal price equals its bid or its ask, and at each of the four vertices of the no-trade region both do. With one costly stock the reduced problem is one dimensional and its free boundary consists of two points.

We allow different proportional costs in the two markets, either sign of correlation, short positions and borrowing subject to solvency. Time is continuous, returns have constant coefficients and preferences have constant relative risk aversion. Our main contributions are threefold. First, we construct the optimal policy through supporting prices, without assuming differentiability of the value function. We prove that the value is finite under a sharp condition on the discount rate, that an optimal plan exists and is unique, and that every pair of supporting prices in the rectangle spanned by the bid and ask prices selects a unique portfolio in the closed no-trade region, namely the portfolio immediately after trading. When the three normalized accounts stay away from zero, a property we call \eqref{nd}, this gives the initial transaction in closed form in terms of four threshold functions, and a shadow price market in which the optimal plan remains optimal (Theorems~\ref{finite} and \ref{policy}). Second, we establish the optimal regularity of the value function and the regularity of the free boundaries. Under \eqref{nd}, $u$ has a globally Lipschitz Hessian and the value function has locally Lipschitz second derivatives. This regularity cannot be improved, because $u$ is not three times continuously differentiable across a single contact arc. The four thresholds are globally Lipschitz and the single contact arcs are real analytic. At a vertex the Hessian of $u$ vanishes, and the cubic rescaling of $u$ converges to a sum of two one dimensional cubics with explicit nonnegative coefficients. If both coefficients are positive at each vertex, the thresholds are continuously differentiable with H\"older continuous derivatives, which vanish at the vertices (Theorems~\ref{policy} and \ref{smooth}). Third, we provide tests for \eqref{nd} and for the positivity of these coefficients in terms of the market parameters. For an explicit family of markets with equal volatilities, correlations between $-0.4$ and $0.4$ and frictionless fractions of at most one quarter in each stock, all conclusions hold for every pair of positive spreads, with no smallness assumption on the costs (Theorem~\ref{market}).

The numerical results of Section~\ref{welfare}, which use logarithmic utility, have the following economic implications.
\begin{itemize}\setlength{\itemsep}{1pt}
\item A change in the spread of one stock can reverse the trading decision in the other stock. At the portfolio marked in Figure~\ref{spreads}, the agent sells stock 1 if the half spread of stock 2 is 10 basis points and waits if it is 50 basis points, although the cost of the stock sold has not changed.
\item A wider spread accommodates a much larger shortfall than excess holding, because consumption draws down cash and moves an underweight position toward its target without a purchase.
\item Correlation changes which joint deviations are inexpensive to carry, and a larger no-trade region need not come with a larger welfare loss.
\item The loss from adjusting consumption is negligible at moderate spreads. The agent responds to transaction costs mainly through portfolio decisions, and entering the market from cash costs less than the fee of buying the frictionless portfolio at once.
\end{itemize}

We now describe the main steps of the analysis. A common consumption process need not visibly determine the risky positions. We use the diffusion of the conditional continuation payoff to identify both positions, including the allocation after a trade at inception. An interior price pair then selects a unique portfolio, a price pair on an edge of the rectangle selects a ray, and a price pair at a corner selects a quadrant. The point from which the ray or quadrant starts is a financial object, the portfolio immediately after trading. The graph of a threshold can continue beyond a point where both prices reach an endpoint, and along that continuation the destination of the joint trade is fixed. The distinction between an individual graph and the perimeter of the no-trade region matters even when each graph is continuously differentiable.

The diffusion in the original state has two drivers and three accounts, and the second order coefficients of the reduced equation degenerate exactly where one of the three normalized accounts vanishes. Thus \eqref{nd} is the condition for uniform ellipticity on the no-trade region. We derive tests for this property from the investment opportunities. One test uses the performance of any feasible strategy. Another uses a bound on the covariance between the marginal utility of consumption and returns, and it covers a family of markets with large as well as small transaction costs. The property concerns the resulting no-trade set and places no exogenous constraint on the agent.

Under \eqref{nd} the Hessian of $u$ is bounded, and outside the no-trade region $u$ satisfies the equation with its coefficients evaluated at the portfolio after trading. An estimate for two optimal plans started at nearby portfolios then gives continuity of the Hessian across the free boundaries. Regularity of the value function does not by itself control the motion of a level set of a marginal price. On the active part of a constraint both entries of the corresponding Hessian row vanish, and an implicit differentiation argument would divide by zero. We bound the mixed second derivative of $u$ by a constant multiple of each pure second derivative, by applying the maximum principle to a minimized directional curvature. In two dimensions one derivative of the Bellman equation supplies the only third derivative that is absent from the curvature estimate. The resulting bound controls the directions of monotonicity uniformly, even at a simultaneous trade, and gives globally Lipschitz thresholds and then a Lipschitz Hessian.

Near a single contact arc, the gap between the active marginal price and its bid or ask solves an obstacle problem with Lipschitz coefficients, and we prove that its right side is positive at the free boundary. The epiperimetric inequality of Weiss \cite{Weiss99} and a partial Legendre transformation as in \cite{KN77,KRS17} then give analyticity of the arc. At a vertex the two obstacle problems are coupled. There we bound the mixed derivative by the smallest eigenvalue of the Hessian, and it follows that every limit of the cubic rescalings is a sum of two one dimensional cubics. When both coefficients are positive, a barrier in a sector and the obstacle estimates at the scale of the distance to the vertex give thresholds with H\"older continuous derivatives up to the vertex. A reflected Brownian stopping problem rules out vanishing coefficients over an explicit range of parameters, and a finite polynomial check in exact integer arithmetic completes the argument.

\subsection{Relation to the literature}
The frictionless benchmark is the continuous time consumption and investment problem of Merton \cite{Merton71}. Magill and Constantinides \cite{MC76} and Constantinides \cite{Const86} explain the economic role of a no-trade interval. Davis and Norman \cite{DN90} solve the consumption problem with one costly stock by a free boundary construction, and Shreve and Soner \cite{SS94} develop the viscosity and regularity theory for this problem. Finite horizon versions are studied by Liu and Loewenstein \cite{LL02} and, through a double obstacle formulation, by Dai and Yi \cite{DY09} and Dai et al. \cite{DJLY09}. Jang et al. \cite{JKLL07} study the implications for liquidity premia. The long run problem with one stock is solved by Dumas and Luciano \cite{DL91} and Gerhold et al. \cite{GGMS14}. The number of active prices is at most one in those problems. With two spreads, differentiating in the first stock does not remove the second constraint.

A second route uses consistent prices and convex duality. Cvitani\'c and Karatzas \cite{CK96}, Deelstra et al. \cite{DPT01} and Czichowsky and Schachermayer \cite{CS16} develop the duality theory, and Kabanov and Safarian \cite{KS09} the approach through solvency cones. Kallsen and Muhle-Karbe \cite{KM10}, Choi et al. \cite{CSZ13} and Herczegh and Prokaj \cite{HP15} construct shadow prices for problems with one stock. In the models with two stocks of Choi \cite{Choi20}, Hobson et al. \cite{HTZ19} and Bichuch and Guasoni \cite{BG18}, one stock can be rebalanced without cost and its position can be optimized locally. Here both price restrictions remain in the state equation. We construct a continuous supporting process before assuming classical differentiability, and it supplies a bound used to prove separation of the accounts from zero.

Portfolio choice with several costly stocks has also been studied by numerical and asymptotic methods. Akian et al. \cite{AMS96} develop a computational treatment of a multidimensional portfolio problem, Muthuraman and Kumar \cite{MK06} compute no-trade regions for many stocks, and Dai and Zhong \cite{DZ10} propose penalty methods. Liu \cite{Liu04} obtains explicit trading bands for uncorrelated returns under constant absolute risk aversion, and Lynch and Tan \cite{LT10} study allocation rules with return predictability. Jane\v{c}ek and Shreve \cite{JS04}, Bichuch and Shreve \cite{BS13}, Soner and Touzi \cite{ST13}, Possama\"i et al. \cite{PST15} and Kallsen and Muhle-Karbe \cite{KMK17} study expansions for small costs. Chen and Dai \cite{CD13} characterize the trading regions of the consumption problem with several stocks and show that the no-trade region has distinct corners. Chen et al. \cite{CDJQ22} investigate long term investment with two costly assets under exponential utility and small correlation. These results motivate distinguishing a change in spread from a change in investment opportunity, and we keep the frictionless fractions fixed in the correlation experiment.

Our analysis is related to elliptic equations with gradient constraints (see Evans \cite{Evans79}, Soner and Shreve \cite{SS89} and Hynd \cite{Hynd13}) and to the obstacle problem (see Caffarelli \cite{Caff98}, Weiss \cite{Weiss99} and Focardi et al. \cite{FGS15}). In a recent preprint, Chen and Qian \cite{CQ26} prove third order Sobolev regularity for concave value functions of singular control problems with a constant gradient constraint, globally in dimension two. In our reduction the constraint set is a rectangle, and the diffusion and the consumption term depend on both the unknown cash requirement and its derivatives. We also study the free boundaries themselves, up to the vertices of the no-trade region. We use a scalar obstacle argument only after the other price is known to be interior. A companion paper \cite{JKOlong} studies the long horizon problem without consumption, where the stationary payoff solves an eigenvalue problem. The two papers share the unit level coordinates and the curvature comparison in two dimensions, and the short common arguments are given in both to keep each paper self-contained. The existence theory, the route to second order regularity and the results at simultaneous contacts are different.

The paper is organized as follows. Section~\ref{model} presents the model and states the main results. Section~\ref{welfare} reports the numerical results and their economic implications. Section~\ref{sec:construction} constructs the optimal policy and proves Theorems~\ref{finite} and \ref{policy}. Section~\ref{sec:regularity} proves the regularity of the trading boundaries and Theorems~\ref{smooth} and \ref{market}. Section~\ref{sec:conclusion} concludes.

\section{The model and main results}\label{model}

\subsection{Accounts and admissibility}

Let $B$ be a standard two dimensional Brownian motion on canonical Wiener space with the usual augmented filtration. The bank account has rate $r\ge0$. The reference prices have unit initial values and dynamics
\[
 \frac{\dd S^i_t}{S^i_t}=\alpha_i\dd t+\sigma_i\dd B_t,\qquad
 \alpha_i=r+b_i,\quad i=1,2 .
\]
The row vectors $\sigma_i$ form an invertible matrix $\sigma$. Write $\Sigma=\sigma\sigma^\top$. A dollar of stock $i$ at the reference price costs $h_i$ dollars to buy and delivers $\ell_i$ dollars upon sale, where $0<\ell_i<h_i$. Rescaling a reference price makes any fixed proportional bid and ask pair possible.

Write $Z=(X,Y_1,Y_2)$ for the accounts in dollars at reference prices and $e_0,e_1,e_2$ for the account axes. The trades $L^i,M^i$ measure cumulative purchases and sales in reference dollars at execution. They are adapted, nondecreasing, right continuous with left limits and finite on bounded intervals. Their values at $0-$ are zero. Consumption $c$ is nonnegative, progressive and locally integrable in time. With $Z_{0-}=z=(x,y)$,
\begin{align}
 \dd X&=(rX-c)\dd t-\sum_i h_i\dd L^i+\sum_i\ell_i\dd M^i,\notag\\
 \dd Y_i&=\alpha_iY_i\dd t+Y_{i-}\sigma_i\dd B+\dd L^i-\dd M^i .\label{state}
\end{align}
Thus the transfer vectors and the diffusion matrix are
\[
 p_i^+=e_i-h_i e_0,\qquad p_i^-=\ell_i e_0-e_i,\qquad
 \D(z)=\begin{pmatrix}0_{1\times 2}\\ \diag(y)\sigma\end{pmatrix}.
\]
The first row of $\D$ is zero. Below $e_i$ in risky coordinates denotes the corresponding axis of $\R^2$.

For $d\in\B=[\ell_1,h_1]\times[\ell_2,h_2]$ put $W_d(z)=x+d^\top y$. The liquidation value and the open solvency cone are
\[
 W(z)=\min_{d\in\B}W_d(z)=x+\sum_i(\ell_i y_i^+-h_i y_i^-),
 \qquad \Ssol=\{W>0\},
\]
where $v^\pm=\max(\pm v,0)$. Admissibility means $W(Z_t)\ge0$ at all times almost surely. We take $z\in\Ssol$. The agent maximizes
\begin{equation}\label{value}
 V(z)=\sup\E\int_0^\infty e^{-\rho t}U(c_t)\dd t,\quad
 U(c)=\begin{cases}c^p/p,&p=1-R\ne0,\\ \log c,&R=1,\end{cases}
\end{equation}
where $R>0$, $\rho>0$, and utility at zero is defined by its right limit. The positive part of log utility is integrable uniformly over the admissible class for each initial endowment, as shown below.

The frictionless risky weights, residual cash weight and optimized growth expression are
\[
 w=R^{-1}\Sigma^{-1}b,\qquad w_0=1-\1^\top w,\qquad
 g_M=r+\frac{1}{2R}b^\top\Sigma^{-1}b .
\]
The vector $\1$ has both entries one. We use $|v|_\Sigma^2=v^\top\Sigma v$ and $\odot$ for componentwise products.

\subsection{Finiteness and a price parametrization}

For $0<p<1$ let $F_k$ be the supremum of $\E W(Z_k)^p$ from one dollar in cash, without consumption, over $k$ years. Set $\lambda_p=\sup_{k\ge1} k^{-1}\log F_k$, where $k$ ranges over integers.

\begin{theorem}\label{finite}
If $p\le0$ the value is finite. For $0<p<1$ it is finite exactly when $\rho>\lambda_p$, with $pr\le\lambda_p\le p g_M$. In the finite case there is an optimal plan. Consumption is unique up to product null sets, and the optimal accounts and cumulative trades are unique up to indistinguishability.
\end{theorem}

The finite case is understood hereafter. Introduce an increasing transformation $J$, its unit derivative $A$ and a scale $H$ by
\[
 J(s)=\begin{cases}s^p/p,&p\ne0,\\ \rho^{-1}\log s,&p=0,\end{cases}
 \qquad A=J'(1),\qquad V=J(H).
\]
This choice makes $H$ homogeneous of degree one. The convex cash requirement and its strict set are defined by
\begin{equation}\label{level}
 H(u(y),y)=1,\qquad
 K=-\B,\qquad \N=\{y:\partial u(y)\cap\inter K\ne\varnothing\}.
\end{equation}
Here $\partial$ applied to a convex function denotes its subdifferential. For a set it denotes the topological boundary. A positive supporting price is $d=-q$, where $q\in\partial u(y)$. Set
\[
 m(q)=\inf_v\{u(v)-q\cdot v\},\qquad
 N_K(q)=\{v:v\cdot(q'-q)\le0\text{ for all }q'\in K\}.
\]

\begin{theorem}\label{policy}
For every $q\in K$ there is a unique $P(q)\in\overline\N$ such that
\begin{equation}\label{fiber}
 \{v:q\in\partial u(v)\}=P(q)+N_K(q).
\end{equation}
The set $\N$ is bounded. If $s=H(z)$, $v=y/s$ and $q\in\partial u(v)$, the optimal initial transaction takes $z$ to $s(u(P(q)),P(q))$. Its purchases and sales are $s(P_i(q)-v_i)^+$ and $s(P_i(q)-v_i)^-$.

Suppose in addition that
\begin{equation*}\tag{ND}\label{nd}
 \inf_{y\in\N}\min\big\{|u(y)|,|y_1|,|y_2|\big\}>0.
\end{equation*}
Then $Du$ maps $\overline\N$ homeomorphically onto $K$, with inverse $P$, and the restriction to the interiors is an analytic diffeomorphism. The four functions
\begin{equation}\label{betas}
 \beta_i^b(t)=\sup\{v_i:u_i(v)=-h_i,\ v_j=t\},\quad
 \beta_i^s(t)=\inf\{v_i:u_i(v)=-\ell_i,\ v_j=t\}
\end{equation}
for $j\ne i$ are globally Lipschitz on $\R$. The map $\Pi=P\circ Du$ satisfies
\begin{equation}\label{clip}
 \Pi_i(v)=\min\{\beta_i^s(v_j),\max\{v_i,\beta_i^b(v_j)\}\}.
\end{equation}
After the initial adjustment, accounts are continuous. The optimal normalized holdings $v_t=Y_t/H(Z_t)$ stay in $\overline\N$. Purchases and sales occur only at the respective thresholds and
\begin{equation}\label{rule}
 c_t=H(Z_t)\big(m(Du(v_t))/A\big)^{1/R}.
\end{equation}
Together with \eqref{state} and the initial adjustment, these conditions determine the optimizer. The prices $-S_t^i u_i(v_t)$ form a shadow market.
\end{theorem}

The simultaneous formula \eqref{clip} uses both original coordinates. In particular the holdings fed into the two threshold functions must be measured on the same utility level. Although the definition of the unit level depends on the normalization of utility, a change in that level rescales both axes together and leaves the actual orders unchanged.

\subsection{Regularity and testable conditions}

Let $S=\overline\N$. A face point of $S$ has one endpoint price. A vertex is $x_*=P(q_*)$ with both $q_{*i}$ endpoints. At a vertex let
\[
 d=-q_*,\quad m=m(q_*),\quad
 \pi_i=d_i x_{*i}/m,\quad
 \epsilon_i=\begin{cases}+1,&d_i=\ell_i,\\-1,&d_i=h_i,\end{cases}
 \quad E=\diag(\epsilon_1,\epsilon_2).
\]
The sign points out of the no-trade set in the corresponding holding coordinate. Define
\begin{equation}\label{sdef}
 s_i=\frac{R d_i}{m}\epsilon_i[\Sigma(\pi-w)]_i,\qquad
 A^*_{ii}=\frac{x_{*i}^2}{2m}\,|(e_i-\pi)^\top\sigma|^2 .
\end{equation}
These $s_i$ are residual derivatives. They are distinct from the slopes of the threshold graphs.

\begin{theorem}\label{smooth}
Under \eqref{nd}, $D^2u$ is globally Lipschitz and $V,H\in C^{2,1}_{\loc}(\Ssol)$. Open single contact arcs are real analytic. At each vertex $s_1,s_2\ge0$ with $s_1+s_2>0$, and
\begin{equation}\label{cubic}
 \frac{u(x_*+\delta E z)-u(x_*)-\delta q_*\cdot E z}{\delta^3}
 \ \longrightarrow\ \sum_{i=1}^2\frac{s_i}{6A^*_{ii}}(z_i^-)^3
 \quad\text{in }C^2_{\loc}(\R^2)
\end{equation}
as $\delta\downarrow0$. If both coefficients at each vertex are positive, the four thresholds belong to $C^{1,\eta}(\R)$ for some $\eta>0$. Their first derivatives vanish at the junctions with the constant parts. Even at a single contact $u$ is not $C^3$ across the boundary.
\end{theorem}

\begin{theorem}\label{market}
Suppose $\Sigma_{11}=\Sigma_{22}=\sigma_*^2$, $\Sigma_{12}=\theta\sigma_*^2$ and
\begin{equation}\label{family}
 -2/5\le\theta\le2/5,\qquad
 b_1=b_2=R\sigma_*^2(1+\theta)a,\qquad 0<a\le1/4 .
\end{equation}
For all strictly positive spreads in the finite regime, \eqref{nd} holds, all three accounts are positive after adjustment and all eight vertex coefficients are strictly positive. Thus all four thresholds are globally $C^{1,\eta}$ for some $\eta>0$. The constants may depend on the market, including its two spreads.
\end{theorem}

Our strategy of proving Theorems~\ref{finite}--\ref{market} consists of the following steps.
\begin{itemize}\setlength{\itemsep}{0pt}
\item[(Step 1)] We prove finiteness, existence and uniqueness of the optimal plan, together with an identification property of the optimal accounts (Section~\ref{found}).
\item[(Step 2)] We identify the portfolio selected by each pair of supporting prices, construct a supporting price process and separate the optimal accounts from zero (Sections~\ref{prices} and \ref{separate}).
\item[(Step 3)] We derive the equation on and beyond the no-trade set, compare the mixed derivative with a minimized curvature and verify the policy (Sections~\ref{curv}--\ref{verification}).
\item[(Step 4)] We study single contact boundaries by a scalar obstacle problem, derive the cubic expansion at simultaneous contacts and test the positivity of its coefficients (Sections~\ref{obapp}--\ref{bern}).
\end{itemize}
The tests in Sections~\ref{separate} and \ref{test} also apply outside \eqref{family}. In particular, equal drifts and equal volatilities are not assumed in the construction of the policy.

\section{Numerical results and economic implications}\label{welfare}
In this section, we report numerical solutions and discuss their economic implications.

\subsection{The cost of trading and the cost of waiting}
We specialize to log utility and symmetric costs around the reference price, $h_i=1+\kappa_i$, $\ell_i=1-\kappa_i$, $0<\kappa_i<1$. In this section we assume the three optimal accounts stay positive after the initial trade, as in Theorem~\ref{market}. This allows all quantities to be expressed as fractions of reference wealth $W^r=X+Y_1+Y_2$. Note that an agent's trading decisions can be compared across fee schedules in the same units. Put
\[
 m^r_i=Y_i/W^r,\qquad
 \lambda^c=c/(\rho W^r),\qquad
 u_M=\log\rho-1+g_M/\rho .
\]
For a reference wealth endowment $W^r_{0-}=1$, let $J_0^r=W^r_0$ denote the fraction retained at the initial transfer. All subsequent integrals of trading volume exclude that transfer.

\begin{proposition}\label{loss}
The normalized utility difference from the frictionless optimum satisfies
\begin{align}
 u_M-\rho V(z)={}&-\log J_0^r+
      \E\sum_i\int_{(0,\infty)}e^{-\rho t}
      \kappa_i\frac{\dd L^i_t+\dd M^i_t}{W^r_t}\notag\\
 &+\E\int_0^\infty e^{-\rho t}
     \left[\tfrac12|m^r_t-w|_\Sigma^2+
        \rho(\lambda_t^c-1-\log\lambda_t^c)\right]\dd t.\label{lossid}
\end{align}
If $\bar\kappa=\max_i\kappa_i$, the last consumption term is at most
$\bar\kappa^2/[2(1-\bar\kappa)^2]$ in total.
\end{proposition}
\begin{proof}
The consumption formula gives $c=\rho(X+d\cdot Y)$ with $d=-Du(v)$, so $\lambda^c=1+(d-\1)^\top m^r$. Positivity of the accounts implies $|\lambda^c-1|\le\bar\kappa$. Apply Taylor's theorem to $\lambda-1-\log\lambda$ at one to get the bound. For $t>0$, the logarithm of reference wealth satisfies
\begin{align*}
 \dd\log W^r_t={}&\big[g_M-\tfrac12|m_t^r-w|_\Sigma^2-\rho\lambda_t^c\big]\dd t\\
  &+(m_t^r)^\top\sigma\dd B_t
        -\sum_i\kappa_i(\dd L^i_t+\dd M^i_t)/W^r_t .
\end{align*}
The drift uses $b=\Sigma w$. Multiply by $e^{-\rho t}$, integrate by parts and substitute $\log c=\log W^r+\log\rho+\log\lambda^c$. Since $W^r/H$ is bounded above and below on $S$, the terminal log term tends to zero in discounted $L^1$ by Section~\ref{verification}. The martingale has bounded discounted quadratic variation. Localization and monotone convergence for the positive trading terms justify taking expectations and give \eqref{lossid}.
\end{proof}

The first line of \eqref{lossid} depends on the actual transfers made over the life of the portfolio. A policy with a high turnover cost can also have a substantial loss from carrying the wrong risk. These two effects are separate even when the agent starts at the frictionless allocation. At a 50 basis point half spread in both stocks the upper bound on the consumption loss is $0.1263$ basis points of log wealth. Thus for these agents the main adjustment to modest spreads can occur in portfolio decisions even though the optimization problem includes consumption at every date.

\subsection{A discrete investment and consumption problem}\label{grid}

We compute the policy in reference weight coordinates, independently of the unit level equation. In a continuous market in \eqref{family}, the optimal portfolio after trading from any nonnegative endowment is on the positive simplex. An initial order from such an endowment to its optimum can be implemented by executing all sales before purchases. The path then uses nonnegative accounts. The grid uses this simplex. Its time step, shocks, interpolation and consumption menu are additional approximations. Reference weights in the figures differ from $y/H$ in \eqref{betas}. For example, in these coordinates a sale of one asset raises the other asset's portfolio fraction even if its dollar holding stays fixed.

Use $N$ subdivisions and grid points $m=(j_1,j_2)/N$ for nonnegative integers with $j_1+j_2\le N$. In this section $m$ denotes reference weights only. Write $u_N(m)$ for the normalized value $\rho V$ at unit wealth in the discrete problem. The continuation at wealth $G$ is $\log G+u_N(m')$. Let $\mathcal I_N$ be linear interpolation on the triangles with sides parallel to the two axes and the vector $(1,-1)$. Equivalently scale the two coordinates by $N$, take their integer parts and use the lower triangle of the unit square if the two fractional parts sum to at most one, the upper triangle otherwise. The weights are nonnegative and sum to one.

An instantaneous purchase ($d'=1$) or sale ($d'=-1$) changes the selected fraction by one mesh interval. The resulting wealth and weights are
\begin{equation}\label{jumpgrid}
 m'_i=m_i+d'/N,\qquad
 G=\frac{1+d'\kappa_i m_i}{1+d'\kappa_i m'_i},
 \qquad m'_j=m_j/G .
\end{equation}
In fact, $G=1-\kappa_i|Gm'_i-m_i|$ and the other dollar holding stays fixed. Exclude actions leaving the simplex. The row value is $\log G+\mathcal I_N u_N(m')$. Another trade can follow without elapsing time.

For a holding step of length $\Delta$, let $D=e^{-\rho\Delta}$, $A_\Delta=(1-e^{-r\Delta})/r$ (equal to $\Delta$ at zero rate), and $m_0=1-m_1-m_2$. Prepay a fraction $\alpha$ from cash to finance a constant consumption rate $\alpha/A_\Delta$ for the step. We use $\alpha=\min\{m_0,(1-D)l\}$ for
\[
 l\in\{0.95,0.98,0.99,0.995,0.998,1,1.002,1.005,1.01,1.02,1.05\}
\]
and exclude zero. For each of four equiprobable sign vectors $\zeta\in\{-1,1\}^2$ the stock gross returns are
\[
 R_i^\zeta=\exp\left((\alpha_i-\Sigma_{ii}/2)\Delta+
                  \sqrt{\Delta}(\Sigma^{1/2}\zeta)_i\right)
\]
with the symmetric square root. Thus the first two log return moments agree with those of the diffusion. Higher moments differ. Set
\[
 G^\zeta=(m_0-\alpha)e^{r\Delta}+\sum_i m_iR_i^\zeta,
 \qquad m_i^\zeta=m_i R_i^\zeta/G^\zeta .
\]
The holding row is
\begin{equation}\label{holdrow}
 (1-D)\log(\alpha/A_\Delta)
   +\frac D4\sum_\zeta\big[\log G^\zeta+\mathcal I_N u_N(m^\zeta)\big].
\end{equation}
The Bellman equation takes the maximum of all available rows in \eqref{jumpgrid} and \eqref{holdrow}. No free boundary fit or smoothing is imposed.

\subsection{Policy iteration and a separate evaluation}

Each row has the form $b_a+P_a u$, with row sum one for a trade and $D<1$ for a holding step. We call a stationary policy proper if its matrix has spectral radius below one. Allowing them in an undiscounted row requires a check that the agent cannot trade forever at zero time.

\begin{lemma}\label{discrete}
For every fixed grid above the Bellman equation has a unique finite fixed point. Exact policy iteration from the policy of holding whenever cash is positive and otherwise selling the larger position reaches it in finitely many improvements, keeping the old action at ties.
\end{lemma}
\begin{proof}
A substochastic matrix on a finite set has spectral radius below one if there is no closed class made entirely of rows summing to one. Note that each state can then reach a row with a deficit in finitely many steps, so some power has every row sum below one. The initial policy is proper. A sale with zero cash leaves strictly positive cash, and linear interpolation preserves that cash fraction in expectation. At least one successor therefore has positive cash.

Suppose the current proper policy has value $u$. Every improved row satisfies $b_a+P_a u\ge u$ at its state. On a closed class of pure trades averaging against an invariant distribution would give a nonnegative average of $\log G$, impossible because each trade has $G<1$. We can conclude that the new policy is proper. Multiplication by its nonnegative resolvent shows that the value increases, strictly somewhere if any row improves. Finiteness of the policy set proves termination. A maximizing policy of any finite fixed point is proper by the same argument. Comparing any two fixed points against each other's maximizing policy and applying the resolvents gives equality.
\end{proof}

The implementation solves the policy equations with a preconditioned biconjugate gradient stabilized method. It changes an action when its improvement exceeds $2\cdot10^{-12}$ and recomputes the maximum absolute Bellman residual over all states. For a separate check we rebuild the chosen rows in Python from dollar flows and individual fractional parts. The primary code interpolates in cumulative weights. The two constructions triangulate the same simplex.

With $P$ the chosen matrix and $e_z$ the grid unit vector at an initial state, the discounted visit vector is $n_z=(I-P^\top)^{-1}e_z$. We compute it on the reachable states. The holding rows have total visit weight $1/(1-D)$ since $n_z^\top(I-P)\1=1$. For a trade row its loss contribution in log units is $-\log G$. On a holding row put $p'=m/(1-\alpha)$ and define
\[
 L(p')=\tfrac14\sum_{\zeta}
 \log\left[(1-\1^\top p')e^{r\Delta}+\sum_i p'_i R_i^\zeta\right],
 \qquad L_*=\max_{p'\ge0,\ \1^\top p'\le1}L(p').
\]
This notation is local to the numerical study. Symmetry and concavity allow maximization on $p'_1=p'_2$ by scalar bisection. Define
\begin{align*}
 K(\alpha)&=(1-D)\log\frac{1-D}{\alpha}
                     +D\log\frac{D}{1-\alpha},\\
 C_\Delta&=u_M-\log\frac{1-D}{A_\Delta}
                        -\frac{D}{1-D}(\log D+L_*).
\end{align*}
With $n_z(a)$ denoting the visits to a state executing row $a$, direct subtraction of \eqref{holdrow} from the constant benchmark gives
\begin{align}
 u_M-u_N(z)={}&\sum_{\rm trades} n_z(a)(-\log G)\notag\\
 &+\sum_{\rm holds} n_z(a)\big[D\{L_*-L(p')\}+K(\alpha)\big]
        +C_\Delta .\label{split}
\end{align}
To see this, note that $G^\zeta$ factors as $(1-\alpha)$ times the gross return on $p'$. The discount weights integrate the constant $(1-D)C_\Delta$ to $C_\Delta$. The three nonnegative terms are fees, the loss from the allocation of invested funds and the loss from allocating funds to the consumption reserve. The last constant measures the difference between the continuous benchmark and its frictionless one step counterpart. Equation \eqref{split} is exact for the discrete model. It also checks the policy evaluation without a simulation sample.

\subsection{Calibration and numerical accuracy}

The annual parameters are $r=0.025$, $\rho=0.06$, $R=1$, $\sigma_*=0.2$ and $a=0.2$. Set $b_i=0.008(1+\theta)$, so a change in correlation keeps the two frictionless weights fixed. The half spread of stock 1 is 50 basis points (bp). We vary that of stock 2 over 10, 50, 100 and 200 bp. Theorem~\ref{market} applies to every diffusion market considered. No numerical decision is used in that proof.

We report wealth equivalent losses
\begin{equation}\label{wel}
 \mathcal W(z)=10^4[1-\exp(u_N(z)-u_M)] .
\end{equation}
This is the number of basis points of initial wealth that could be deducted in the frictionless benchmark to match the computed utility. The two initial positions are the frictionless target $z_T=(0.2,0.2)$ and cash $z_C=(0,0)$ in risky fractions. We denote their losses by $\mathcal W_T,\mathcal W_C$. The quantities in \eqref{split} are additive in log wealth. They should be transformed by \eqref{wel} after summation.

\begin{table}[t]
\caption{Grid sensitivity at equal 50 bp half spreads and correlation 0.2}\label{refine}
\centering\small
\begin{tabular}{@{}rrrrrrrr@{}}
\toprule
$N$ & $1/\Delta$ & States & Hold & Lower & Upper & $\mathcal W_T$ & $\mathcal W_C$\\
\midrule
200&16&20,301&504&12.5&23&28.21&41.93\\
300&24&45,451&1,114&12.33&23&27.72&41.44\\
400&32&80,601&1,966&12.25&23&27.48&41.16\\
600&48&180,901&4,397&12.33&23&27.2&40.88\\
\midrule
400&16&80,601&1,869&12.5&22.75&27.63&41.27\\
400&64&80,601&2,064&12.25&23&27.69&41.44\\
\bottomrule
\end{tabular}
\par\smallskip
\begin{minipage}{.98\linewidth}\footnotesize
Hold counts all nodes at which time advances. Lower and upper are the extreme stock 1 percentages among hold nodes at a stock 2 weight of $20\%$. Losses are in bp of initial wealth. The last two rows vary time resolution at fixed spatial resolution.
\end{minipage}
\end{table}

Table~\ref{refine} gives the main refinement experiment. On changing from $(400,32)$ to $(600,48)$ the loss from the target changes by $0.28$ bp and the central lower endpoint by $0.08$ percentage points. The upper endpoint stays at $23\%$. In the four additional refinements at the extreme fees or correlations, the absolute change in target loss is below $0.33$ bp. The two fixed mesh rows show why decreasing the time step alone need not improve the answer. More frequent interpolation can offset the improvement in temporal resolution.

Across all 25 solutions the largest absolute Bellman residual is less than $2.1\cdot10^{-12}$. The independently rebuilt chosen rows have maximum absolute residual below $2.1\cdot10^{-13}$. The largest discrepancy in the two sides of \eqref{split}, after multiplication by $10^4$, is below $10^{-8}$ bp. These are algebraic checks. They do not bound error relative to the diffusion problem. The finite consumption menu, four point shock law and grid discretization remain approximations. In particular the reported threshold locations are mesh estimates. We use the analytic results for boundary smoothness.

\subsection{A change in one spread can reverse the decision in the other stock}

Consider an agent with $24\%$ of reference wealth in the first stock, $13\%$ in the second and the remaining $63\%$ in cash. The first holding exceeds its frictionless target, the second falls short. At correlation $0.2$ and half spreads of 50 and 10 bp the grid policy selects a sale of stock 1 as the first trade. When the second spread rises to 50 bp the agent waits. The agent also waits at 200 bp. These decisions agree on both the 400 and 600 grids. The fee on the stock initially sold has not changed.

Figure~\ref{spreads} shows why a central cross section can miss this effect. At a second holding of $20\%$, the upper stock 1 hold endpoint is $23\%$ at 10 bp and $22.83\%$ at 200 bp on the finer grid. The change is only one mesh interval. At a second holding of $13\%$, the low cost hold set has no points at all. The first trade in the computation is one step of a sequence. The order of two nearly simultaneous market orders has less economic content than the decision to start trading. Here that latter decision also changes.

At fixed first holding $20\%$, the lower stock 2 hold endpoint falls from $16\%$ to $7\%$ between the extreme spreads on the fine grid. The upper endpoint rises from $22.17\%$ to $23.5\%$. A wider spread thus accommodates a much larger shortfall than excess holding in this experiment. To understand the asymmetry, keep shares fixed temporarily. Consumption draws down cash. Holding the other flows fixed, this withdrawal alone increases each risky share of total wealth at rate $m^r_i c/W^r$. An initially underweight position can move toward its target without a purchase. An overweight position experiences the same pressure in the opposite direction relative to its target.

\subsection{Correlation changes which imbalances can be carried}

\begin{figure}[t]
\centering
\includegraphics[width=\linewidth]{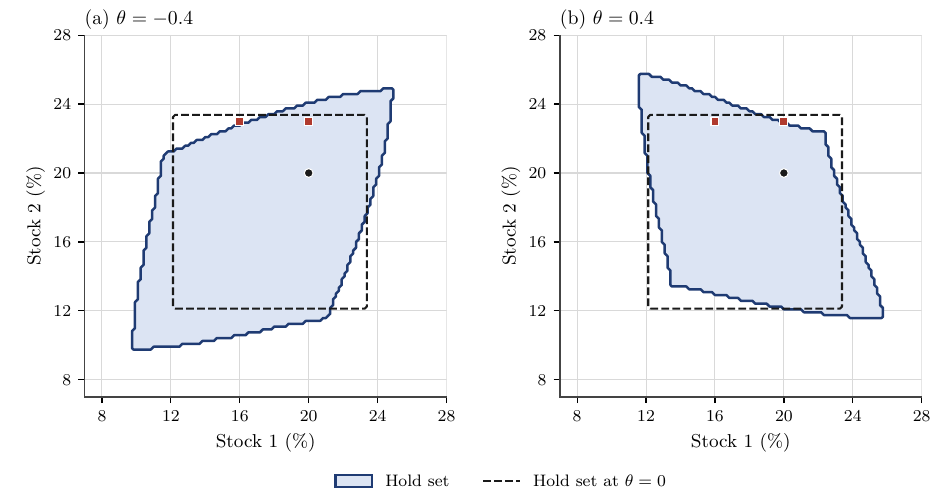}
\caption{Correlation and the direction of joint inaction. The filled regions use the grid with $N=600$. The dashed contour is the solution at zero correlation on the grid with $N=400$. Both half spreads are 50 bp and the dot marks $(20\%,20\%)$. The squares denote $(16\%,23\%)$ and $(20\%,23\%)$. The axes use reference wealth percentages.}
\label{correlation}
\end{figure}

The quadratic allocation term in \eqref{lossid} under equal volatilities is
\[
 \frac{\sigma_*^2}{4}\left[
   (1+\theta)(m^r_1+m^r_2-2a)^2+
   (1-\theta)(m^r_1-m^r_2)^2\right].
\]
For negative correlation a common change in the two holdings is relatively inexpensive. A long position in one stock then partly hedges a long position in the other. For positive correlation the difference of the two holdings becomes cheaper to carry. The two shapes in Figure~\ref{correlation} reflect these changes. The comparison keeps the frictionless fractions fixed by changing the two excess drifts with correlation. It is not a comparative static at fixed expected returns.

For example, at a second holding of $23\%$ on the fine grid the horizontal hold interval is $[16.67,24.67]\%$ at correlation $-0.4$ and $[11.83,19.67]\%$ at $0.4$. At $(16\%,23\%)$ the decision changes from selling stock 2 to waiting. At $(20\%,23\%)$ it changes from waiting to selling stock 2. These examples show how a single observed position in stock 2 can be insufficient to infer its optimal trade. The signs of the two changes persist on the 400 grid.

\begin{table}[t]
\caption{Joint inaction and welfare at fixed frictionless weights}\label{comparison}
\centering\small
\begin{tabular}{@{}rrrrrrrr@{}}
\toprule
$\theta$ & $\kappa_2$ & Lower 2 & Upper 2 & Area & Mean 1 & $\mathcal W_T$ & $\mathcal W_C$\\
\midrule
$-0.4$&10&15.5&22.75&93.9&18.92&20.45&27.81\\
&50&11.5&24&156&18.6&31.17&41.87\\
&100&9.75&24.25&187.5&18.47&42.02&54.33\\
&200&10&24.5&220.9&18.36&62.5&72.49\\
\midrule
$0$&10&16&22.25&73.1&19.51&18.84&27.1\\
&50&12.25&23.25&126.6&19.51&28.72&41.76\\
&100&9.75&23.5&156&19.44&39.39&55.7\\
&200&7&23.75&187.8&19.31&59.8&76.94\\
\midrule
$0.2$&10&16&22&70.9&19.61&17.95&26.34\\
&50&12.25&23&122.9&19.64&27.48&41.16\\
&100&10&23.25&154.4&19.65&38.01&55.34\\
&200&7&23.5&190.4&19.62&58.3&76.78\\
\midrule
$0.4$&10&16&22&74.1&19.69&17.09&25.44\\
&50&12.25&22.75&130&19.77&26.38&40.56\\
&100&9.75&23&164.7&19.81&36.76&54.75\\
&200&6.75&23.25&205&19.8&56.93&75.56\\
\bottomrule
\end{tabular}
\par\smallskip
\begin{minipage}{.98\linewidth}\footnotesize
$N=400$, $1/\Delta=32$, $\kappa_1=50$ bp. The second half spread and wealth losses are in bp. Lower 2 and Upper 2 are the smallest and largest percentages in stock 2 among hold nodes with $20\%$ in stock 1. Area is the hold count times $(100/N)^2$, in squared percentage points. Mean 1 is the discounted average percentage in stock 1 at hold dates starting at the target, with weights $(1-D)n_{z_T}$. It is not a stationary distribution mean.
\end{minipage}
\end{table}

Table~\ref{comparison} also illustrates a limitation of region area as a welfare measure. At equal 50 bp half spreads, increasing correlation from $-0.4$ to zero reduces the area from $156$ to $126.6$ and the target loss from $31.17$ to $28.72$ bp. A further increase to $0.4$ raises the area to $130$ while lowering the loss to $26.38$ bp. The probability of visiting different parts of the region and the risk cost of a given displacement both matter. The discount weighted first holding falls from $18.92\%$ to $18.36\%$ when the second fee rises from 10 to 200 bp at correlation $-0.4$. At $0.2$ it stays within $0.05$ percentage points of $19.61\%$ on the same fee grid. The sensitivity of the first stock therefore depends on the return environment.

\subsection{Trading costs and welfare from different endowments}

\begin{figure}[t]
\centering
\includegraphics[width=\linewidth]{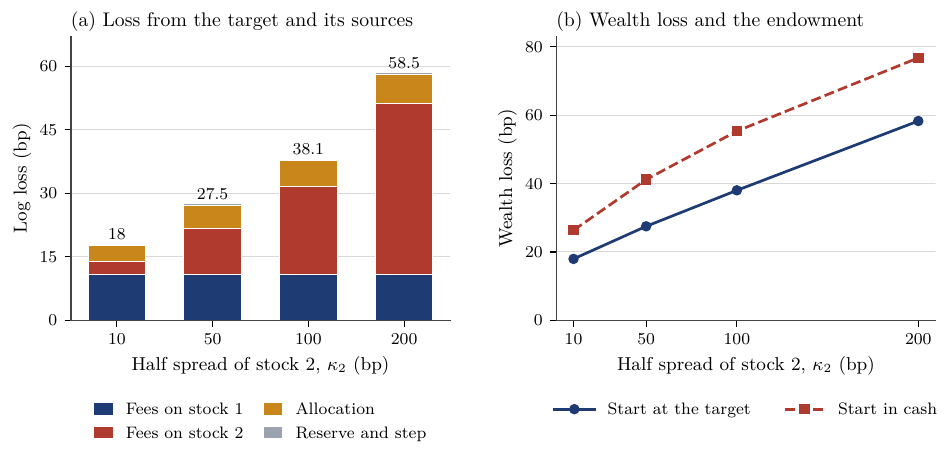}
\caption{Welfare effects at correlation $0.2$ and a 50 bp half spread in stock 1. Panel (a) reports the additive log loss from \eqref{split} in bp. Its last component combines the consumption reserve with the one step benchmark adjustment. Panel (b) converts each total loss to initial wealth using \eqref{wel}. Lines connect computed points. Both panels use $N=400$ and $1/\Delta=32$.}
\label{welfarefig}
\end{figure}

At the symmetric baseline, stock 1 and stock 2 each account for $10.89$ bp of the $27.52$ bp log loss from the target. The allocation loss is $5.325$ bp. The consumption reserve contributes $0.0133$ bp and the discrete benchmark adjustment $0.4032$ bp. These entries are computed from expected discounted visits, with no simulated holding horizon. At a 200 bp second half spread the second stock's fee term rises to $40.28$ bp. The first stock's fee term is $10.9$ bp, despite the change in the boundary seen in Figure~\ref{spreads}. The allocation loss rises to $6.79$ bp. A substantial state dependent policy response can therefore coexist with little change in aggregate expenditure on trading the first stock.

Figure~\ref{welfarefig} compares an endowed agent with an agent entering from cash. At the baseline, starting from cash increases the wealth loss from $27.48$ to $41.16$ bp. The difference of $13.68$ bp is below the $19.96$ bp mechanically paid by buying straight to the frictionless fractions, which would retain only $1/(1+0.005\cdot0.4)$ of initial wealth. The optimal entrant can stop buying earlier. The welfare difference also reflects the distinct future holdings and is not an estimate of the initial fee. At the largest second spread the difference is $18.48$ bp even though the target loss has more than doubled.

\section{Construction of the optimal policy}\label{sec:construction}
In this section, we prove Theorems~\ref{finite} and \ref{policy}. We first establish finiteness, existence and identification, together with the bounds
\begin{equation}\label{bounds}
 c_* W\le H\le C_* W
\end{equation}
for strictly positive constants $c_*$ and $C_*$. We then study supporting prices, the separation of the accounts from zero and the equation satisfied by the cash requirement, and we verify the policy.

\subsection{Finiteness, existence and identification}\label{found}
\paragraph{Uniform bounds over successive investment periods.} We give the details because a comparison with frictionless utility alone can leave a range of discount rates untreated. Let $\vartheta=\sigma^{-1}b$ and $\xi_t=\exp(-rt-\vartheta^\top B_t-|\vartheta|^2t/2)$. For every fixed price $d\in\B$, the deflated account $\xi W_d$ plus cumulative deflated consumption is a nonnegative local supermartingale. Trading subtracts nonnegative costs. Choosing a mark attaining $W(z)=w_z$ at the initial date gives
\begin{equation}\label{budget}
 \E\left[\xi_T W(Z_T)+\int_0^T\xi_t c_t\dd t\right]\le w_z .
\end{equation}
The same inequality holds conditionally from a stopping time with the appropriate deflator ratio, by selecting from the four vertex prices. In particular, zero liquidation wealth precludes subsequent consumption.

For $0<\gamma<1$ the budget and H\"older's inequality give
\begin{align}
 \E W(Z_T)^\gamma
 &\le w_z^\gamma \exp\left\{\gamma
      \left(r+\frac{|\vartheta|^2}{2(1-\gamma)}\right)T\right\},\notag\\
 \E\int_0^1e^{-\rho t}c_t^\gamma\dd t&\le C_\gamma w_z^\gamma .\label{block}
\end{align}
For the second bound apply H\"older on time and probability, pairing $(\xi c)^\gamma$ with $e^{-\rho t}\xi^{-\gamma}$. For $p<0$, minimizing the expected discounted power of order $p$ on the first year under \eqref{budget} gives the reverse bound $C_p w_z^p$ with $C_p>0$. Note that the minimizer is proportional to $(e^{\rho t}\xi_t)^{-1/R}$, by the supporting line of the convex power. Liquidation followed by consumption $\kappa w_z e^{(r-\kappa)t}$ for sufficiently small $\kappa>0$ gives a finite payoff of the same order. For log, the budget supporting line at $\rho w_z e^{-\rho t}/\xi_t$ and the bank plan with $\kappa=\rho$ give
\[
 \log(\rho w_z)+r/\rho-1
 \le\rho V(z)\le
 \log(\rho w_z)+(r+|\vartheta|^2/2)/\rho-1.
\]
Choose $\gamma>0$ so small that the growth exponent in \eqref{block} is below $\rho$. Applying the conditional one year inequality successively bounds the discounted positive log tail by a summable geometric series. These arguments prove \eqref{bounds} for $p\le0$.

We need a uniform way of restarting a positive power problem from an arbitrary portfolio. Fix a strictly interior price $\nu$. We claim that
\begin{equation}\label{reset}
 \E W_\nu(Z_1)^\gamma\le C_\gamma w_z^\gamma,\qquad 0<\gamma<1.
\end{equation}
Use on $[0,1]$ the probability $\QQ$ with density $e^r\xi_1$. At an initial minimizing mark $d$, the discounted marked wealth plus discounted consumption and all discounted trading costs equals $w_z+N$, where
\[
 N_t=\int_0^t e^{-rs}(d\odot Y_{s-})^\top\sigma\dd B_s^\QQ .
\]
This is a nonnegative local martingale after adding $w_z$. For $0<\gamma'<1$, its maximal tail is bounded by $\min(1,w_z/u)$ at height $u$. Integrating that bound and applying the martingale maximal inequalities after localization yields
\[
 \E^\QQ\left[\sup_{t\le1} W_d(Z_t)^{\gamma'}
       +\left(\int_0^1 |Y_t|^2\dd t\right)^{\gamma'/2}\right]
   \le C w_z^{\gamma'} .
\]
We used invertibility and $d_i\ge\ell_i>0$. The discounted account marked at $\nu$ is a nonnegative supermartingale under $\QQ$. Conditional Jensen at each $t<1$, followed by integration in $t$, bounds its terminal moment of order $\gamma'$ by the last display since $W_\nu\le W_d+C|Y|$. Taking $\gamma'>\gamma$ and changing back by H\"older proves \eqref{reset}.

Now take $\gamma=p\in(0,1)$. Denote the terminal supremum from $z$ by $F_k(z)$. Cash $C W_\nu(z)$ can reproduce $z$ and leave a nonnegative bank balance. Note that $W_\nu(z)$ bounds $|z|$ and the acquisition cost is at most $|x|+\sum_i h_i|y_i|$. At an arbitrary initial position, use \eqref{reset} for the first year and this reproduction bound for the remaining $k-1$ years. Liquidating immediately gives the other direction. With $F_0=1$ and $F_k\ge F_{k-1}$ by banking for a year, we obtain
\[
 w_z^p F_k\le F_k(z)\le C w_z^p F_k,\qquad k\ge1.
\]
Liquidate at an integer intermediate date and use a fresh scaled strategy for the lower bound, and apply the preceding conditional upper bound for the converse. This gives
\[
 F_j F_k\le F_{j+k}\le C F_j F_k .
\]
Superadditivity of $\log F_k$ and iteration on multiples of $k$ imply
\[
 C^{-1}e^{k\lambda_p}\le F_k\le e^{k\lambda_p}.
\]
The growth bounds in Theorem~\ref{finite} follow by banking and \eqref{block}.

Removing consumption from a strategy only increases terminal cash. Thus on the $k$th unit interval the expected discounted power consumption is at most $Cw_z^p e^{-(\rho-\lambda_p)k}$. This proves the positive power upper bound and a uniform tail estimate for $\rho>\lambda_p$. The lower bound follows by spending liquidation wealth over the first year. If $\rho\le\lambda_p$, allocate $w_z/N$ to each of $N$ separate accounts driven by the same prices. For $k=1,\ldots,N$, invest the $k$th account up to $k$ with unit terminal moment at least $F_k/2$, then liquidate it and spend the proceeds at a constant rate over $[k,k+1)$. Superadditivity of $W$ ensures admissibility of the sum. Consumption intervals are disjoint, so $pV(z)\ge C' w_z^p N^{1-p}$ with $C'>0$ independent of $N$. This covers equality in the discount criterion.

\paragraph{Compactness on finite intervals and attainment.} For the interior price $\nu$ let $D_t^\nu=W_\nu(Z_t)$ and put $K_t^\nu=\int_0^t c_s\dd s+\sum_i[(h_i-\nu_i)L_t^i+(\nu_i-\ell_i)M_t^i]$. Solvency implies $D_t^\nu\ge W(Z_t)+c_\nu|Y_t|$. Consequently
\[
 \dd D^\nu=D^\nu_-(\alpha^\nu\dd t+\gamma^\nu\dd B)-\dd K^\nu
\]
with both coefficients bounded uniformly over plans. They are obtained by dividing the marked drift before consumption and the diffusion by $D^\nu_-$, and set to zero when that account vanishes. With $G$ the stochastic exponential for the homogeneous part,
\[
 D^\nu_t=G_t\left(W_\nu(z)-\int_{[0,t]}G_s^{-1}\dd K^\nu_s\right).
\]
The bracket is nonnegative and nonincreasing. For each $T<\infty$ and $m\ge1$ this gives
\begin{equation}\label{mom}
 \E\left[\sup_{t\le T}|Z_t|^m+
 \left(\int_0^T c_t\dd t+\sum_i(L_T^i+M_T^i)\right)^m\right]
 \le C_{m,T}W_\nu(z)^m .
\end{equation}
In fact $K^\nu_T\le W_\nu(z)\sup_{t\le T}G_t$ and bounded stochastic coefficients give all these moments by the exponential martingale inequality.

Take a maximizing sequence with finite utilities. Regard each plan as a single nonnegative random variable on a disjoint union. Use the product of probability and Lebesgue measure on each unit consumption interval and a copy of probability space for each cumulative trade component at each strictly positive rational time. Give these countably many spaces positive weights summing to one and decreasing fast enough for \eqref{mom} to bound the combined first moments. We may take forward convex combinations converging almost surely on this union. To see this, minimize the expectation of $e^{-f}$ to within $1/k$ over the finite convex hull of the $k$th tail and call the chosen variable $f_k$. The infima increase to a limit. Comparing two choices with their midpoint shows that their expected Jensen gap tends to zero. On $[0,N]$ this gap is at least $e^{-N}|f_j-f_k|^2/8$, while the probability of either variable exceeding $N$ is at most $C/N$. Hence the choices are Cauchy in probability and a subsequence converges almost surely to a finite limit. The same weights combine consumption and every trade. Concavity preserves the maximizing property.

Use the progressive lower limit for consumption and right limits of the rational limits for cumulative trades. Right continuity of the filtration gives adaptedness. On a set of full probability the limiting consumption is locally integrable by Fatou. At each positive common continuity time $t$ of the limiting trades, squeezing by rational dates proves weak convergence of the trade measures on $[0,t]$, including any mass converging to zero time. In the formula
\[
 Y^i_t=S_t^i\left(y_i+\int_{[0,t]}(S_s^i)^{-1}\dd(L^i-M^i)_s\right)
\]
the kernels are continuous. Hence risky holdings converge at such $t$, as do the cash terms involving trades. Fatou for discounted consumption gives $X_t\ge\limsup X_t^k$. Solvency follows first at continuity times and then everywhere by right continuity. On finite intervals \eqref{mom} implies uniform integrability of positive utility parts by sublinear growth. The tail estimates above extend this to the infinite horizon with discounting. Fatou for the negative parts proves attainment. Mixing any two optimizers gives uniqueness of consumption by strict concavity. It is positive almost everywhere. For $p>0$, mixing in a fraction $\epsilon$ of a strictly positive deterministic bank consumption stream gains order $\epsilon^p$ on a putative zero set of positive product measure, while the loss elsewhere is at most of order $\epsilon$. For the other utilities finiteness suffices.

\paragraph{Continuation on the original filtration.} For every bounded stopping time $\tau$ the prefix inequality is
\begin{equation}\label{prefix}
 V(z)\ge\E\left[\int_0^\tau e^{-\rho t}U(c_t)\dd t
                         +e^{-\rho\tau}V(Z_\tau)\right]
\end{equation}
whenever the expression is defined, with equality along an optimum. To justify conditioning, take nonanticipating versions on canonical Wiener space, keep the stopped past fixed and concatenate a fresh Brownian path. Rational time solvency and right continuity give admissibility for almost every past. The original atom at the stopping time belongs to the prefix. For the reverse construction, enumerate rational interior states $z_j$ with chosen continuations that are optimal up to $\eps$. For interior $z'$ take the first $j$ with $W(z'-z_j)>0$ and $V(z_j)>V(z')-\eps$. Continuity of the finite concave value gives such a $j$ by approximating a slightly smaller cash position. Liquidate the difference and bank it. The selection is measurable and the new continuation is within $2\eps$. On the boundary use zero consumption. Pasting first on compact sets also shows that a strictly suboptimal continuation on a set of positive probability would contradict optimality. The argument holds conditionally between bounded stopping times.

Let $I_\infty$ denote the realized total discounted utility of an optimizer. Then
\begin{equation}\label{mart}
 e^{-\rho t}V(Z_t)+\int_0^t e^{-\rho s}U(c_s)\dd s
     =\E_t I_\infty .
\end{equation}
The right side has a continuous version. At rational dates \eqref{mart} holds simultaneously. For $p\le0$ the bounds on $H$ exclude approach to zero liquidation on a compact time interval, since the continuation value would diverge to $-\infty$. For $p>0$ conditional future utility is strictly positive at every bounded stopping time by positivity of consumption. Apply this to the first zero of the continuous discounted continuation process on a bounded interval. Its minimum there is strictly positive almost surely. The rational date identities, \eqref{bounds} and path limits now give \eqref{mart} at all times, with the same continuation value at both ends of every jump. The statement includes time zero. Note that the paths and their left limits are contained in a path dependent compact subset of $\Ssol$ over every bounded time interval.

\begin{lemma}\label{ident}
Two initial states of equal value with a common supergradient of $V$ have the same optimal accounts after trading on the same Brownian space.
\end{lemma}
\begin{proof}
The value at the midpoint equals the common value. The averaged controls are optimal there, with the same consumption as both original optimizers. By \eqref{mart} the three continuation values coincide, say with $J_t^o$. At each time take a measurable supergradient $G_t$ at the midpoint $\bar Z_t$. One can use the least norm element of the closed convex superdifferential, which has a locally bounded closed graph. Equality at the midpoint implies that $G_t$ supports both portfolios and annihilates $\Delta Z_t=Z^1_t-Z^2_t$. Writing $\delta_h$ for a forward increment, we have
\[
 \delta_h J_t^o\le G_t\cdot\delta_h\bar Z_t
                    -\tfrac12|G_t\cdot\delta_h\Delta Z_t|.
\]
Multiply by $\1_{\{\bar Z_t\in K_0\}}$ for a compact $K_0\subset\Ssol$, take expectations and integrate over $t\in[0,T]$. The expected integral of the absolute term is $O(h)$. In fact, the projected martingale increment of $\bar Z$ has zero mean. Integrated expected increments of total variation cost at most $h$ times expected total variation by Fubini and \eqref{mom}. For the left side use \eqref{mart} and integrability of both utility parts on $[0,T+1]$.

Divide by $\sqrt h$. The martingale increment can be replaced by $\D(\Delta Z_t)(B_{t+h}-B_t)$ with error $o(\sqrt h)$ in integrated mean by the isometry and time translation in $L^2$. Conditional Gaussian integration and exhaustion by compacts show that
\[
 \sigma^\top\diag(Y^1_t-Y^2_t)(G_{1,t},G_{2,t})^\top=0
\]
almost everywhere. Positivity of both components and full rank give equality of risky positions. The supporting identity gives equality of cash, and right continuity gives indistinguishability. For identical initial endowments the net trades coincide. Opposite trades of a stock cannot have a common positive part. Deleting that part leaves the stock unchanged and frees cash in the amount of the spread times the deleted measure. If positive with positive probability by some deterministic date, the extra bank balance could finance a strict consumption improvement thereafter. The common part is adapted, as is seen from pathwise total variation. Jordan decomposition gives uniqueness of both cumulative controls. This completes the proof of Theorem~\ref{finite}.
\end{proof}

\subsection{Supporting prices and the initial trade}\label{prices}

We first establish the geometry without \eqref{nd}. We use the bounds \eqref{bounds}, the continuation identity \eqref{mart} and the identification property of Lemma~\ref{ident} from Section~\ref{found}. By this property, two initial states with the same value and a common supergradient of $V$ lead to identical optimal accounts after trading.

\paragraph{The equation and the unit level.} Let $a_0=r$, $a_i=\alpha_i$ for $i=1,2$, and $\sigma_0=0$. Write
\[
 \LL f(z)=(a\odot z)\cdot Df(z)
   +\tfrac12\tr\big(\D(z)^\top D^2f(z)\D(z)\big),\qquad
 \UU(k)=\sup_{c>0}\{U(c)-kc\}.
\]
Here $a$ denotes the vector of account drifts only in expressions with $z$. The optimizing rate is $I(k)=k^{-1/R}$ and
\[
 \UU(k)=R k^{-p/R}/p\quad(p\ne0),\qquad
 \UU(k)=-1-\log k\quad(p=0).
\]
The Bellman equation is
\begin{equation}\label{vi}
 \min\left\{\rho V-\LL V-\UU(V_x),\
            \min_{i,\pm}(-p_i^\pm\cdot DV)\right\}=0
       \quad\text{in }\Ssol .
\end{equation}
At the boundary only zero future consumption is possible.

\begin{lemma}\label{visc}
The value is concave, continuous and strictly increasing in cash. It solves \eqref{vi} in the viscosity sense.
\end{lemma}
\begin{proof}
It follows from mixing admissible controls that the value is concave. For any supergradient $G$ the immediate transfer inequalities imply $\ell_iG_0\le G_i\le h_iG_0$. Scaling gives $G\cdot z=pV(z)>0$ for powers and $G\cdot z=1/\rho$ for log. We can deduce that $G_0>0$. Concavity and finiteness give continuity and strict increase in cash. For a lower test use the prefix inequality \eqref{prefix} with an immediate trade and, separately, a constant consumption rate until exit from a small ball or a deterministic time. The local It\^o formula and passage to zero time give the supersolution inequalities. A lower test has the cash slope of the value by concavity.

For an upper test $\phi$ it suffices to exclude a strictly positive minimum. On a small closed ball a strict violation would bound all four trade losses and $\rho\phi-\LL\phi-\UU(\phi_x)$ below by a common positive number. An upper test gives a supergradient at its contact, so the ball may be chosen with $\phi_x>0$. The test may cease to touch along the optimal path. Cut any exiting jump at the sphere and charge only the part inside the ball, including when the jump occurs at inception. The remaining transfer can only reduce value from that intermediate state. Internal jumps are evaluated by integrating the gradient of the test along each segment. Stop also at time one and localize the variation if necessary. It\^o's formula would make the expected discounted test plus accumulated utility strictly smaller than its initial value, by at least a positive constant times expected discounted elapsed time. If no exit jump occurs at inception, the elapsed time is positive by right continuity. An exit jump at inception instead incurs a strictly positive charge for the part up to the sphere. Since the final test dominates the continuation, this contradicts \eqref{mart}.
\end{proof}

The epigraph of $u$ is the convex upper contour $\{V\ge J(1)\}$. Existence and uniqueness of the level follow from \eqref{bounds} and strict cash monotonicity. With $\sigma_K(y)=\max_{q\in K}q\cdot y$,
\[
 C_*^{-1}\le u(y)-\sigma_K(y)\le c_*^{-1},\qquad
 \partial u(y)\subset K .
\]
The second assertion follows by testing a subgradient along long rays. The function $H$ is concave since it is positive, homogeneous and has convex upper contours. More explicitly, adding the two normalized portfolios with weights proportional to their scales proves superadditivity. At $z=(u(y),y)$ the superdifferential of the value is
\begin{equation}\label{support}
 \partial^+V(z)=\left\{\frac{A}{m(q)}(1,-q):q\in\partial u(y)\right\},
 \qquad C_*^{-1}\le m(q)\le u(0).
\end{equation}
Note that the supporting inequality for $u$ applied to $z'/H(z')$ gives $H(z')\le(x'-q\cdot y')/m(q)$. Conversely, restrict a supergradient of $H$ to its unit level and use the radial identity. The increasing differentiable change $J$ multiplies the supporting vectors by $A$ there. At scale $s$ the vectors for $V$ have the additional factor $s^{-R}$.

\paragraph{The set of holdings selected by a price.} Define the decreasing function
\begin{equation}\label{Ddef}
 D(m)=\frac{\rho J(1)-\UU(A/m)}{A}
   =\begin{cases}(\rho-Rm^{p/R})/p,&p\ne0,\\
                   \rho(1-\log(\rho m)),&p=0 .
     \end{cases}
\end{equation}
For $q\in\inter K$, the minimum defining $m(q)$ is attained by coercivity. At any minimizer $y$, the upper test $J((x'-q\cdot y')/m(q))$ has strict price constraints. Equation \eqref{vi} yields
\[
 D(m)-r-b\cdot\pi+\tfrac R2|\pi|_\Sigma^2\le0,\qquad
 \pi=-q\odot y/m .
\]
Consequently
\begin{equation}\label{ell}
 \tfrac R2|\pi-w|_\Sigma^2\le g_M-D(m)\le g_M-D(u(0)).
\end{equation}
Since each $\ell_i>0$, this bounds $y$ uniformly. Approaching a boundary price by interior prices and using the closed graph of $\partial u$ proves attainment there as well.

Fix $q$ and write $\mathcal X(q)=\{y:q\in\partial u(y)\}$. The unit portfolios for any two points of $\mathcal X(q)$ share the gradient in \eqref{support} and have equal value. By Lemma~\ref{ident} their optimal state at zero is common. Denote its risky part by $P(q)$. Each trade has nonpositive pairing with the common gradient. The sum must have zero pairing, since the value does not change. Thus the gradient also supports the destination, and $y-P(q)\in N_K(q)$ for every $y\in\mathcal X(q)$. Conversely, adding any vector in $N_K(q)$ to $P(q)$ preserves membership in $\mathcal X(q)$, by the supporting inequality for the convex conjugate of $u$, which has domain $K$. This proves \eqref{fiber}. The cone contains no line, so its translate has a unique origin. We call $P(q)$ the origin of the price set. This proves the transaction formula, including independence of the selected support.

For $q^\circ\in\inter K$ and $q_t=q+t(q^\circ-q)$, $t\downarrow0$, every limit point $y'$ of $P(q_t)$ lies in $\mathcal X(q)$. Monotonicity of the subdifferential gives $(q^\circ-q)\cdot(y'-P(q))\ge0$. The inequality is strict in the reverse direction for every nonzero normal displacement. Thus we can conclude that $P(q_t)\to P(q)$. In particular \eqref{ell} holds on the full box with $y=P(q)$, and $P$ is Borel, being a limit of continuous interior inverses.

\paragraph{A performance test and the small spread limit.}\label{small} Suppose a feasible plan from one dollar of cash yields $V_B$ with $J^{-1}(V_B)>0$. Since $u(0)=1/H(1,0)$,
\[
 D_B=D(1/J^{-1}(V_B))\le D(u(0)),\qquad
 B_*^2=\frac{2}{R}(g_M-D_B).
\]
The bank policy gives $D_B=r$. The distances in the $\Sigma$ metric from $w$ to the three account planes give the sufficient condition
\begin{equation}\label{dist}
 B_*^2<
 \min\left\{\frac{w_1^2}{(\Sigma^{-1})_{11}},
             \frac{w_2^2}{(\Sigma^{-1})_{22}},
             \frac{w_0^2}{\1^\top\Sigma^{-1}\1}\right\}.
\end{equation}
To see this, note that the cash at an origin equals $m(1-\1^\top\pi)$ and the risky holdings equal $m\pi_i/d_i$. Equation \eqref{support} bounds $m$ below. The test uses only a lower bound on performance.

If $\rho>p g_M$ and $w_0w_1w_2\ne0$, \eqref{dist} applies for sufficiently small spreads around one. We give a construction that allows signed positions. Set $k=(\rho-pg_M)/R$ for power utility and $k=\rho$ for log utility. From cash one, acquire the signed holdings $w$, consume at the constant rate $k$ and keep the shares fixed until time $\Delta$ or the first exit of either price ratio from $[1-\eps,1+\eps]$. Liquidate and restart at the resulting scale. For fixed small $\eps$, then small $\Delta$ and spreads, the explicit account equations keep liquidation wealth in $[1/2,2]$ throughout a unit cycle. The duration $\tau$ and final factor $G$ have independent, identically distributed copies across cycles. The cycles do not accumulate since $\E\tau>0$.

For powers the expected payoff is
\[
 \frac{k^p}{p}\,
 \frac{\E[(1-e^{-\rho\tau})/\rho]}{1-\E[e^{-\rho\tau}G^p]}
\]
when the denominator is positive. At fixed $\Delta$, the liquidation factors converge uniformly as costs tend to zero. At zero cost the probability of stopping early is smaller than every power of $\Delta$, by a Brownian maximum bound. It\^o's formula, using the initial drift $r+b^\top w-k$ and variance $|w|_\Sigma^2$, gives
\[
 \E[e^{-\rho\tau}G^p]=1+\{p(g_M-k)-\rho\}\Delta+o(\Delta)
                     =1-k\Delta+o(\Delta).
\]
Thus the denominator is positive for fixed sufficiently short cycles and sufficiently small costs. The iterated payoff limit is $k^{-R}/p$. With log utility the renewal sum equals
\[
 \rho^{-1}\log k+\frac{\E[e^{-\rho\tau}\log G]}
                            {\rho(1-\E e^{-\rho\tau})}.
\]
The numerator in the fraction is $(g_M-k)\Delta+o(\Delta)$ at zero costs. Both limits give $D_B\to g_M$, proving the assertion. When $b=0$, in contrast, the budget bound of Section~\ref{found} is attained by liquidation and consumption from the bank. Both risky holdings are then zero. This illustrates why the separation issue arises.

\subsection{Separating the optimal accounts from zero}\label{separate}

The test \eqref{dist} can be conservative. An ellipsoid obtained from the bank payoff can intersect a stock axis even when the optimal portfolio never approaches it. We use the return that an agent forgoes by remaining near that axis. This requires a marginal utility process before we have differentiability of the value.

\paragraph{Propagation of a supporting price.} \begin{lemma}\label{lift}
Given $G\in\partial^+V(z)$, an optimizer from $z$ admits a continuous process $Q$ supporting $V$ at both $Z_t$ and $Z_{t-}$, with $Q(0)=G$. For a locally square integrable matrix $\Gamma$,
\begin{align}
 \dd Q_i&=\big[(\rho-a_i)Q_i-\sigma_i\Gamma_i^\top\big]\dd t
                                    +\Gamma_i\dd B,\quad i=0,1,2,\label{adj}\\
 Q_0&=c^{-R}\quad\dd t\,\dd\Prob\text{-almost everywhere},\notag\\
 (h_iQ_0-Q_i)\dd L^i&=(Q_i-\ell_iQ_0)\dd M^i=0 .\label{comp}
\end{align}
Write $d=Q_y/Q_0$, $m=W_d(Z)/H(Z)$, $\pi=d\odot Y/W_d(Z)$, $v=\sigma^\top\pi$ and $C=Q\cdot Z=A H^p$. The Brownian coefficient of $V(Z)$ is $C v^\top$.
\end{lemma}
\begin{proof}
A value preserving jump must cost zero in every supporting vector at its starting point, by the signs of the four pairings. Each such vector therefore supports the endpoint. In particular $G$ supports $Z_0$. At each deterministic rational date the continuation is optimal and has no additional initial trade. The result on initial transactions implies that $Z/H$ is then bounded by a fixed constant. Path limits give this bound at every date and left limit. The stops
\[
 \tau_k=k\wedge\inf\{t:H(Z_t)\notin(1/k,k)\text{ or }|B_t|\ge k\}
\]
increase to infinity and confine all accounts to deterministic compact subsets of $\Ssol$ by \eqref{bounds} and continuity of $H(Z)$. Take $k$ large enough to include the initial point.

Let $S^0=e^{rt}$ and $D_t^S=\diag(e^{-\rho t}S_t^i)_{0\le i\le2}$. For $s\le t\le\tau_k$ stopping times set $\mathcal C_t=D_t^S\partial^+V(Z_t)$. We claim that for bounded $\mathcal F_s$-measurable vectors $h$,
\begin{equation}\label{trans}
 \min_{\zeta\in\mathcal C_s}h\cdot\zeta
       \ \ge\ \E_s\min_{\zeta\in\mathcal C_t}h\cdot\zeta .
\end{equation}
After trading at $s$, add $\epsilon\diag(S^i_s)h$ to the starting accounts, hold all dollar controls and the stopping rule fixed, and compare continuation values at $t$. The displacement at $u\in[s,t]$ is exactly $\epsilon\diag(S^i_u)h$. Both signs of a small perturbation are solvent uniformly up to the stop. Subtract the optimal equality from the conditional prefix inequality, discount to zero and take the right derivative. Local Lipschitz continuity on compact sets and the formula for one-sided derivatives of concave functions give \eqref{trans}.

The conditional expectations of the selections of $\mathcal C_t$ form a weakly compact convex subset of $L^2(\mathcal F_s)$, since the terminal selections form a bounded closed convex set in $L^2(\mathcal F_t)$. The minimum against any linear functional is evaluated pointwise before taking expectations, using a measurable least norm minimizer. Truncation extends \eqref{trans} to square integrable $h$. Separation therefore implies that every selection at $s$ is the conditional expectation of a selection at $t$.

Apply this fact along an arbitrary finite ordered list of stopped rational dates ending at $\tau_k$, starting with $G$. The requirements on the terminal selection that its conditional expectations belong to the corresponding sets are weakly closed. The finite intersection property imposes all rational dates simultaneously. The Brownian martingale of these conditional expectations has a continuous version. The closed graph of the superdifferential gives both the right and left support properties. To make the choices consistent, take terminal selections for successively larger $k$, restrict each martingale to earlier stops, and pass to a diagonal weak subsequence of the earlier terminal values. The bounds on each earlier compact set are uniform. Conditional expectation is weakly continuous, so the stopped processes agree. Dividing the local martingale by $D_t^S$ and using martingale representation gives \eqref{adj}.

For the cash coordinate add $\epsilon$ at time $t$ and consume the increment at rate $\epsilon e^{r(s-t)}/h$ on $[t,t+h]$, leaving all future trades unchanged. The extra balance stays nonnegative. The supporting inequality and conditional optimality imply
\[
 Q_0(t)\ge \E_t\left[\frac1h\int_t^{t+h}
                e^{(r-\rho)(s-t)}U'(c_s)\dd s\right]
\]
by monotone convergence of utility quotients. Truncate $U'(c)$ above. The conditional forward averages of the truncated process converge to it in product $L^1$ on bounded intervals by time translation and contraction. Removing the truncation gives $Q_0\ge c^{-R}$ almost everywhere.

Let us denote $\dd F^{\rm tr}=\sum_i(p_i^+\dd L^i+p_i^-\dd M^i)$. In the product rule for $Q\cdot Z$ the covariation cancels the terms containing $\sigma_i\Gamma_i^\top$. Compare its drift with \eqref{mart}, using $Q\cdot Z=pV(Z)$ for powers and $Q\cdot Z=1/\rho$ for log. This yields
\[
 Q\cdot\dd F^{\rm tr}=(Q_0 c-c^p)\dd t,\qquad c^0=1.
\]
The left side is nonpositive and the right side nonnegative. Both are zero and each transfer has zero pairing on its support.

Finally $V(Z)$ is a continuous semimartingale by \eqref{mart}. Its increments lie between the pairings with the two endpoint supergradients. Divide the inequalities by $\sqrt h$. On a stopped interval the finite variation increments divided by $\sqrt h$ tend to zero in product measure, by integration in the starting time. For a stochastic integral with integrand $K$, its scaled increment differs from $K_t(B_{t+h}-B_t)/\sqrt h$ by $o(1)$ in product $L^2$ after localization, by the isometry and translation continuity. Continuity of $Q$ then identifies the Brownian coefficient as $Q^\top\D=Cv^\top$ by the full support of the conditional Gaussian increment. This reasoning uses no second derivative of $V$.
\end{proof}

\paragraph{A bound on the price of risk.} Write $\chi=1-\1^\top\pi=X/W_d(Z)$, $e=\sigma^{-1}\1$, $z_0=\Gamma_0/Q_0$ and
\[
 N=-\D(Z)^\top\Gamma/C-Rvv^\top,\qquad
 \mathcal E(\pi)=g_M-D(u(0))-\tfrac R2|\pi-w|_\Sigma^2 .
\]

\begin{lemma}\label{traceweak}
Almost everywhere in time and probability, $N$ is symmetric positive semidefinite and
\begin{equation}\label{weak}
 \tfrac12\tr N\le g_M-D(m)-\tfrac R2|\pi-w|_\Sigma^2\le\mathcal E(\pi),
 \qquad \chi(z_0+Rv^\top)=e^\top N.
\end{equation}
\end{lemma}
\begin{proof}
The product rule for $C=A H^p$ and Lemma~\ref{lift} give
$Z^\top\Gamma=-RCv^\top$. Since $\D e=(0,Y)$ and $e^\top v=1-\chi$, this proves the row identity.

We give the details for the second order bound. Stop as in Lemma~\ref{lift}, localizing the quadratic variations and total variation when necessary. Extend stopped paths constantly and multiply diffusion coefficients by the stopping indicator. In product measure,
\[
 h^{-1/2}(\delta_h Z,\delta_h Q)=(\D\zeta_h,\Gamma\zeta_h)+o(1),
 \qquad \zeta_h=(B_{t+h}-B_t)/\sqrt h .
\]
The increment argument at the end of Lemma~\ref{lift} proves this formula. Given the past, take finitely many independent Brownian continuations. The same approximation holds jointly. Supergradients $G_j$ and states $z_j$ on any cycle satisfy $\sum_j G_j\cdot(z_{j+1}-z_j)\ge0$. Apply this to the endpoints on the copies, subtract the common starting support, divide by $h$ and use the Gaussian law. For almost every starting pair $(t,\omega)$,
\[
 \sum_j (\Gamma u_j)\cdot\D(u_{j+1}-u_j)\ge0
\]
for every finite cycle in $\R^2$. A strict violation for a rational cycle on a set of positive measure persists on open neighborhoods of positive conditional Gaussian probability. This contradicts convergence in product measure. Two point cycles give the sign. Subdividing the sides of a rectangle and reversing its orientation shows that the linear field $\D^\top\Gamma u$ has zero circulation, hence is symmetric as a matrix. The same calculation for $H$ uses its support $Q/J'(H)$, whose diffusion is $(\Gamma+RQv^\top)/J'(H)$. It gives $N\succeq0$.

For the factor $1/2$, let $B_h^o=Q_t\cdot\delta_h Z-\delta_h V(Z)\ge0$. We claim
\begin{equation}\label{half}
 B_h^o/h=-\tfrac12\zeta_h^\top\D^\top\Gamma\zeta_h+o(1)
 \quad\text{in product measure}.
\end{equation}
For fixed $k$ take $\lambda_j=j/k$. With the past fixed, replace future Brownian increments at elapsed time $s$ by $\lambda_j(B_{t+s/\lambda_j^2}-B_t)$ for $j>0$, and evaluate the stopped pair after time $\lambda_j^2 h$. Each transformed path has the original conditional law. The scaled increments of these pairs are jointly $\lambda_j(\D\zeta_h,\Gamma\zeta_h)+o(1)$. Use the initial pair at $j=0$. The last pair is the actual endpoint. The construction is measurable using nonanticipating versions on canonical space, and product null sets are preserved by Fubini. Sandwich the value differences between consecutive pairs by their supporting planes and sum. After subtracting the initial linear term, the coefficients of the same quadratic form are $(k-1)/(2k)$ and $(k+1)/(2k)$, up to errors vanishing for fixed $k$. Tightness of the form and then $k\to\infty$ prove \eqref{half}.

Integrate against any bounded nonnegative predictable weight in time and expectation. Truncation of the two nonnegative quantities in \eqref{half} and conditional Gaussian integration give the lower limit with density $-\tr(\D^\top\Gamma)/2$. In the upper limit use \eqref{state} and \eqref{mart}. Every future trade increment paired with the initial support is nonpositive. Martingales have zero conditional mean. The remaining drift averages converge in integrated mean by localization and translation. Consequently
\[
 -\tfrac12\tr(\D^\top\Gamma)
 \le Q\cdot(a\odot Z)-Q_0 c-\rho V+U(c)
 = C\{r+b\cdot\pi-D(m)\}
\]
almost everywhere before the stops. Removing them, subtracting $R|v|^2/2$ after division by $C$, and completing the square gives \eqref{weak}.
\end{proof}

\paragraph{A strip in which a sale is unattractive.} Suppose $\chi\ge\chi_*>0$ on the ellipsoid $\{\mathcal E\ge0\}$. Then $z_0$ is bounded by \eqref{weak}. The least eigenvalue of the symmetric part of $e\sigma_i$ is $(1-\sqrt{\Sigma_{ii}}|e|)/2$ since $\sigma_i e=1$. The drift relevant for the ask gap satisfies
\begin{equation}\label{lower}
 b_i+\sigma_i z_0^\top\ge
 b_i-R(\Sigma\pi)_i-\frac{\sqrt{\Sigma_{ii}}|e|-1}{\chi}\mathcal E(\pi)
 =:B_i(\pi).
\end{equation}

\begin{proposition}\label{strip}
If $B_i$ is strictly positive throughout $\{\mathcal E\ge0,\ \pi_i\le0\}$, then $\inf_{q\in K}P_i(q)>0$.
\end{proposition}
\begin{proof}
Compactness extends the strict bound to $B_i\ge\eta>0$ for $\pi_i\le\delta$ on the same ellipsoid, with some $\delta>0$. If the intersection is empty the conclusion already follows by compactness of the ellipsoid. Write $g=h_i-d_i$, $w_i^o=Y_i/H$ and let $\gamma_i$ be the diffusion row of $g$. On any fixed horizon introduce Brownian motion $\widetilde B=B-\int(\sigma_i^\top+z_0^\top)\dd t$ by a bounded change of drift. Equation \eqref{adj} and the quotient rule give
\[
 \dd g=d_i(b_i+\sigma_i z_0^\top)\dd t+\gamma_i\dd\widetilde B .
\]
Also, $H$ has diffusion $Hv^\top$ and relative drift $(\rho V-U(c))/C+R|v|^2/2$ under the original law. These relative coefficients are bounded by the scaled consumption formula and the ellipsoid. Thus under the changed law
\[
 \dd w_i^o=w_i^o\beta_t\dd t+
 w_{i-}^o(\sigma_i-v^\top)\dd\widetilde B+H^{-1}(\dd L^i-\dd M^i)
\]
with bounded $\beta_t$.

Choose $d_0>0$ so small that $w_i^o\le d_0$ implies $\pi_i\le\delta$. For a smooth increasing cutoff $\psi$ equal to zero below zero and to one above one, define
\[
 f(w')=(h_i-\ell_i)\psi\big(1+K_0^{-1}\log(w'/d_0)\big)
 \quad(w'>0),\qquad f(w')=0\quad(w'\le0).
\]
The quantities $|w'f'|$ and $|(w')^2 f''|$ are $O(K_0^{-1})$. Start from any origin with its own support. On $\{D^o:=g-f(w_i^o)>0\}$ purchases are excluded by \eqref{comp} and sales can only increase $D^o$, even at jumps. The continuous drift is at least $\ell_i\eta-O(K_0^{-1})$. Fix $K_0$ large. For small $\lambda>0$ the discounted process $e^{-\lambda t}D^o$ is a bounded submartingale up to its first passage below $\epsilon>0$ or time $T$, provided it starts above $\epsilon$. The first passage from above is continuous since $g$ is continuous and a purchase requires $g=0$. Optional sampling yields $D_0^o\le\epsilon+(h_i-\ell_i)e^{-\lambda T}$. Let $T\to\infty$ and then $\epsilon\downarrow0$. At an interior support $g(0)>0$, so $P_i(q)>d_0 e^{-K_0}$. The radial limit proved after \eqref{ell} extends the bound to $K$.
\end{proof}

\paragraph{Application to equal investment opportunities.}\label{familystep} In \eqref{family}, $D(u(0))>r$. Note that the bank optimizer consumes at rate $k$ times the bank balance, with $k=(\rho-pr)/R$ for powers and $k=\rho$ for log. Buy a small amount $\epsilon$ of stock $i$ at zero, keep the same consumption until a fixed $T$, then sell and use the optimal bank policy. For sufficiently small $\epsilon$ the remaining cash stays positive until $T$. The derivative at zero of the expected payoff improvement is a positive constant times $\ell_i e^{\alpha_i T}-h_i e^{rT}$. Differentiation is justified by the deterministic positive lower cash bound for fixed $T$ and integrability of the price. Choose $T$ large. This proves strict improvement.

Let us define $A_b=(1+\theta)a$. On the ellipsoid we have
\[
 0<A_b t-\tfrac12(\pi_1^2+2\theta\pi_1\pi_2+\pi_2^2),
 \qquad t=\pi_1+\pi_2 .
\]
The quadratic form is at least $(1+\theta)t^2/2$, giving $0<t<4a\le1$ and hence uniform cash separation. If $\pi_i\le0$, write $\pi_j=t-\pi_i$. The quadratic form is then at least $t^2$, so $t<2A_b$, and $(\Sigma\pi)_i/\sigma_*^2\le 2\theta^+ A_b$. Moreover $\mathcal E/(R\sigma_*^2)\le A_b^2/2$. It follows that
\[
 \frac{B_i(\pi)}{R\sigma_*^2 A_b}
 \ge 1-2\theta^+
 -\left(\sqrt{\frac{2}{1+\theta}}-1\right)
                   \frac{A_b}{2(1-2A_b)}>0 .
\]
For clarity, on the intervals $[-0.4,0]$, $[0,0.3]$ and $[0.3,0.4]$ the term subtracted last is bounded above by $0.207$, $0.193$ and $0.141$, respectively, using the left endpoint for the square root and the right for $A_b$. These bounds are smaller than $1$, $0.4$ and $0.2$. Proposition~\ref{strip} for both stocks proves \eqref{nd} in this family with no upper bound on either spread ratio $h_i/\ell_i$.

\subsection{The equation on and beyond the no-trade set}\label{curv}

From this point on we assume \eqref{nd}. We first derive a uniformly elliptic equation for $u$ at strict portfolios. The argument at a price endpoint has two parts. A deterministic equation identifies a quadratic expansion at the origin of the corresponding price set. A short time comparison of optimal portfolios identifies limits of the interior Hessian. The second step matters because a second order Taylor expansion alone need not imply continuity of the Hessian.

\paragraph{Strict portfolios.} Write $q=Du(y)$, $m=u-y\cdot q$ and $L=D^2u(y)$ wherever these derivatives exist. When the four arguments are independent define
\begin{align}
 C(y,q,m)&=(I+yq^\top/m)\diag(y)\sigma,\qquad
 \A(y,q,m)=CC^\top/(2m),\label{coeff}\\
 f(y,q,m)&=D(m)-r+b\cdot(y\odot q)/m
                 +R|y\odot q|_\Sigma^2/(2m^2),\notag\\
 \F(y,q,m,L)&=\A(y,q,m):L+f(y,q,m).\notag
\end{align}
We use the Frobenius inner product on matrices. We distinguish the matrix $C$ from the scalar $Q\cdot Z$ used in Section~\ref{separate}.

\begin{lemma}\label{strict}
The set $\N$ is open. On $\N$ the function $u$ is real analytic,
\begin{equation}\label{pde}
 \F(y,Du,u-y\cdot Du,D^2u)=0,\qquad 0<D^2u\le L_0 I .
\end{equation}
The matrix $\A$ is uniformly elliptic there. The gradient $Du$ exists on the plane and is globally Lipschitz with constant $L_0$.
\end{lemma}
\begin{proof}
Suppose at $(u(y),y)$ there are distinct supergradients of $V$, one strictly inside the price restrictions. Denote their mean by $G$ and difference by $d'$. Since $d'\cdot(u(y),y)=0$ and $u(y)\ne0$, the risky part of $d'$ is nonzero. The smaller supporting affine function lies below $V(z)+G\cdot h-N(d'\cdot h)^2$ at $z+h$ for sufficiently small $h$, for each $N>0$. This upper test has strict price inequalities and makes the first term of \eqref{vi} grow by $N|\D^\top d'|^2$. Its coefficient is positive by \eqref{nd}. This is impossible. The closed graph and local boundedness of the superdifferential now give openness and continuous differentiability throughout the strict region.

On a fixed sign sector divide by $|x|$ and take coordinates $\log|y_i/x|$. By homogeneity, the value has form $|x|^p F$ for powers and $\rho^{-1}\log|x|+F$ for log. In the new coordinates the second order part is $\Sigma:D^2F/2$. The cash marginal at unit $|x|$ is $\sgn(x)(pF-\sum F_i)$ or $\sgn(x)(1/\rho-\sum F_i)$, strictly positive. Test functions of these coordinates lift to the full equation, so the remaining terms are continuous functions of the coordinates, $F$ and $DF$, analytic in their arguments. The interior regularity of the linear constant coefficient equation first gives $W^{2,l}_{\loc}$ for every finite $l>1$. Sobolev embedding and Schauder estimates then give smoothness, followed by analytic regularity \cite{GT01,Morrey58}. The implicit equation for $u$ preserves analyticity.

At a unit state put $\omega=(1,-q)/m$. Euler's identity and twice differentiating the unit contour give
\begin{equation}\label{rec}
 D^2V(z)[h,h]=-A\left[
 \frac{(h_y-y(\omega\cdot h))^\top L(h_y-y(\omega\cdot h))}{m}
                        +R(\omega\cdot h)^2\right].
\end{equation}
Note that $DH=\omega$, $D^2H\,z=0$ and the tangent vector $(q\cdot v,v)$ has the curvature $-v^\top Lv/m$ with respect to $H$. Substituting \eqref{rec} in \eqref{vi} gives \eqref{pde}. Since $\det(I+yq^\top/m)=u/m$, compact bounds and \eqref{nd} give uniform ellipticity. The trace and $L\succeq0$ give the upper Hessian bound.

For strict positivity, suppose $L e=0$ for a unit direction $e$. The nonnegative function $u_{ee}$ has a minimum zero, so $q_e,q_{ee},m_e,m_{ee}$ vanish. Moreover $C_{ee}=2e(q\odot e)^\top\sigma/m$ is killed by $L$. For any $v,h$ the second derivative at zero of $(e+th)^\top L(y+tv)(e+th)$ is nonnegative, giving
\[
 v^\top(\partial_{ee}L)v+4h^\top(\partial_e L)v+2h^\top Lh\ge0 .
\]
Use the matching columns of $C,C_e$ as $v,h$ and sum, using the symmetry of third and fourth derivatives. This gives $\partial_{ee}\tr(C^\top L C)\ge0$. The remaining second derivative of \eqref{pde} is $R|q\odot e|_\Sigma^2/m^2>0$, a contradiction.

For interior $q$, $P(q)$ is the unique inverse and the inverse function theorem gives $D^2(-m)(q)=L(P(q))^{-1}\succeq I/L_0$. Thus the conjugate $-m$ is strongly convex in the interior. It extends with the same inequality to the closed rectangle by radial continuity. This continuity follows also from \eqref{fiber} and the uniform bound on $P$, by evaluating the two minima at each other's origins. For arbitrary $q\in\partial u(y)$, $q'\in\partial u(y')$, the strong supporting inequalities along the segment give
\[
 (q-q')\cdot(y-y')\ge |q-q'|^2/L_0.
\]
Taking $y'=y$ gives differentiability everywhere and the general inequality gives the Lipschitz bound. Since the derivative of $s u(y/s)$ in $s$ equals $m\ge C_*^{-1}$, the implicit equation $x=s u(y/s)$ gives $V,H\in C^{1,1}_{\loc}$.
\end{proof}

\paragraph{What equation holds on a trading ray?} Set $\Pi(y)=P(Du(y))$. By \eqref{fiber}, the maps $Du$ and $m$ have the same values at $y$ and $\Pi(y)$. Boundedness of the origins implies that $u_i(y)$ equals $-\ell_i$ for all sufficiently large $y_i$ and $-h_i$ for all sufficiently negative $y_i$, uniformly in the other coordinate.

\begin{lemma}\label{projected}
Almost everywhere on $\R^2$,
\begin{equation}\label{ext}
 \F(\Pi(y),Du(y),m(Du(y)),D^2u(y))=0 .
\end{equation}
At $y^*=P(q^*)$ with $q^*\in\partial K$ the map $\Pi$ is continuous and $Du$ is differentiable. Its derivative $L^*$ annihilates every active coordinate, is positive semidefinite and satisfies $\F(y^*,q^*,m(q^*),L^*)=0$.
\end{lemma}
\begin{proof}
Fix the set $I$ of endpoint indices and their slopes $a_I$. Use coordinates $(w',t)$ for the active and remaining entries. There is at most one $t$. Define
\[
 k(t)=\inf_{w'}\{u(w',t)-a_I\cdot w'\},\qquad
 E_t=\{w':u(w',t)=a_I\cdot w'+k(t)\}.
\]
The affine tails show that a single vector far enough out in the corresponding directions realizes the infimum for every $t$. We can easily check that $k$ is convex and $C^{1,1}$. Equality is equivalent to $D_Iu=a_I$ and then $D_{I^c}u=Dk(t)$. If the remaining price is interior, $q=(a_I,Dk(t))$ and \eqref{fiber} gives $P(q)=(w_*(t),t)$, $E_t=w_*(t)+N_{K_I}(a_I)$. When both prices are endpoints omit $t$ and take $k$ constant.

At every second order Taylor point of $u$, $\F(y,q,m,L)\ge0$. In fact, the upper quadratic with Hessian enlarged by $\epsilon I$ gives a lower test for $V$ through the scale equation. Apply the supersolution inequality and let $\epsilon\downarrow0$. Almost everywhere on the equality set $L=\diag(0,D^2 k)$, by applying the Sobolev level set property to the difference from $a_I\cdot w'+k(t)$ and then to its first derivatives. By Fubini and continuity, for almost every such $t$ the polynomial
\[
 w'\longmapsto\F((w',t),q,m,\diag(0,D^2k(t)))
\]
is nonnegative on $E_t$. It is strictly convex, since the free rows of $C$ are affine in the active positions and the last term of $f$ is strictly convex there.

We prove equality at $w_*(t)$. Use a Taylor polynomial $\psi$ for $k$ at $t$ with its Hessian lowered by $\epsilon I$. On a small closed interval $k(s)-\psi(s)\ge\epsilon|s-t|^2/4$. Choose $h$ pointing strictly into the active price box and minimize
\[
 u(w',s)-(a_I+\delta h)\cdot w'-\psi(s)
\]
over this interval and all $w'$. The affine tails bound the minimizing $w_\delta$ uniformly. Comparison at any $w'\in E_t$ gives
\[
 0\le k(s_\delta)-\psi(s_\delta)\le\delta h\cdot(w_\delta-w').
\]
Therefore $s_\delta\to t$, and every limit of $w_\delta$ maximizes $h\cdot w'$ on $E_t$, hence equals $w_*(t)$. For small $\delta$ both slopes are interior. At the minimum $L\succeq\diag(0,D^2k(t)-\epsilon I)$. Equation \eqref{pde} gives the reverse inequality in the successive limits $\delta\downarrow0$ and $\epsilon\downarrow0$. This also proves the claim when there is no free index. Combining the finitely many equality sets proves \eqref{ext}.

If $y\to y^*$, any limit $v$ of $\Pi(y)$ lies in $\mathcal X(q^*)$. Both $y^*-v$ and $v-y^*$ are normals, by closedness of the normal graph and \eqref{fiber}. They are zero. Consider now
\[
 u_r(z)=r^{-2}\big[u(y^*+rz)-u(y^*)-rq^*\cdot z\big].
\]
The gradients are equi-Lipschitz, and \eqref{ext} has coefficients converging uniformly on rescaled compact sets to constants at $y^*$. Every subsequential $C^1_{\loc}$ limit satisfies the constant equation on the plane by weak convergence of the bounded Hessians. Its Hessian is bounded and harmonic after a linear change of variables, hence constant. The active first derivatives have fixed sign and their limits are linear, so the active rows vanish. In the plane this leaves at most one diagonal entry, uniquely fixed by the trace. All limits agree. This proves the asserted differentiability of $Du$.
\end{proof}

\paragraph{Closing the set of strict portfolios.} The following estimate is proved in Section~\ref{traceapp}. We state it here to specify exactly where continuity of the second derivative enters the analysis.

\begin{lemma}\label{transportlemma}
Let $z^*=(u(y^*),y^*)$ be as in Lemma~\ref{projected} and let $\Lambda^*$ be the matrix from \eqref{rec} with $L=L^*$. There is a neighborhood of $z^*$ with the following property. If strict unit portfolios $z_k$ converge in that neighborhood to a unit portfolio over any $y\in\mathcal X(q^*)$, then $D^2V(z_k)\to\Lambda^*$.
\end{lemma}

\begin{proposition}\label{homeo}
The map $Du:S\to K$ is a homeomorphism. The function $u$ is twice continuously differentiable and $L(y)=L(\Pi(y))$ on $\R^2$. Equation \eqref{ext} holds everywhere.
\end{proposition}
\begin{proof}
For a limit $y$ as in Lemma~\ref{transportlemma}, use the common tangents $(q^*\cdot h,h)$ in \eqref{rec} to recover the same limit $L^*$. Passing to \eqref{pde} gives $\F(y,q^*,m,L^*)=0$. For $v\in N_K(q^*)$ we have
\[
 u(y'+v)\le u(y')+q^*\cdot v
\]
with equality at $y'=y^*$. Translating an upper quadratic test from $y^*$ therefore shows $\F(y^*+v,q^*,m,L^*)\ge0$. Along any nonzero normal ray this is a strictly convex quadratic, by the active zero rows and the strictly convex part of $f$. It cannot have two zeros. Thus $y^*$ is isolated in $S\cap\mathcal X(q^*)$.

This intersection is connected. Note that it equals the intersection over $k\ge1$ of the closures of $P(B_{1/k}(q^*)\cap\inter K)$, by continuity of $Du$ and the interior inverse. These are nested compact connected sets. We can conclude that the intersection is the singleton $\{y^*\}$. This proves bijectivity and therefore the homeomorphism by compactness. The Hessian on the interior has a continuous limit on $S$, by Lemma~\ref{transportlemma} and diagonal approximation.

On the open interval of a face where $Dk$ is interior, \eqref{ext} and the unique remaining Hessian entry give $k''(t)=L_{jj}(P(a_i,k'(t)))$ almost everywhere, in the corresponding order of coordinates. The right side is continuous there. Integration gives $k\in C^2$. At a normal translate use the lower support $a_I\cdot w'+k(t)$ and the translated upper quadratic from the origin. These agree to second order. For a vertex the quadratic terms are both zero. Rescaling and using the Lipschitz gradient as in Lemma~\ref{projected} yields differentiability of $Du$ at every translate with the same Hessian. Continuity follows from that on $S$ and continuity of $\Pi$. This also upgrades \eqref{ext} to a pointwise identity.
\end{proof}

\subsection{Transport of curvature to a contact portfolio}\label{traceapp}

We prove Lemma~\ref{transportlemma}. We use only the $C^{1,1}$ regularity in Lemma~\ref{strict}, the expansion at the origin in Lemma~\ref{projected}, and the support process. In particular the following argument does not presume that the process is already a continuous reflection.

\paragraph{A common stopped neighborhood.} Fix a price $q^*$, a unit origin $z^*=(u(y^*),y^*)$ and the set $I$ of endpoint indices. Let $p_i$ be the transfer vector having zero pairing with $DV(z^*)$ for $i\in I$. The transfer is inwards. Set $Q=DV(Z)$ and write $A_i$ for the cumulative amounts in these directions. For starts in a sufficiently small neighborhood of $z^*$ there is a common stopping time
\[
 \tau=t_0\wedge\inf\{t:|B_t|\ge b_0\},\qquad t_0,b_0>0,
\]
up to which the paths stay in a fixed small closed ball about $z^*$, only these transfers occur and their total variation is bounded by a deterministic constant.

To prove this, take a ball with a larger concentric ball avoiding the axes and the solvency boundary and with all other price inequalities strict. Up to a first exit, cutting a jump on the sphere if necessary, complementarity allows only one sign of trades in each active stock. Along a value preserving jump the gradient is constant on the segment by concavity and the common support. The rates of consumption are bounded on the larger ball. The growth factors and their inverses are $1+O(t_0+b_0)$ before the stop. The share equations bound $A_i$ by a constant times the diameter of the ball plus $O(t_0+b_0)$. Variation of constants now gives, including any partial exit jump,
\begin{equation}\label{localization}
 Z_t=z+\sum_{i\in I}p_i A_i(t)+O(t_0+b_0).
\end{equation}
On the path on the right with the error deleted, integrate the value gradient along the finite variation part and all jump segments. The Lipschitz gradient and \eqref{comp} bound its total value change by $C(t_0+b_0)$. If exits remained possible for starts tending to $z^*$ and parameters tending to zero, some limit on the sphere would be $z^*+\sum_i p_i a_i'$ with nonnegative $a_i'$ and unchanged value. This point would have the same supporting price, whereas \eqref{fiber} allows only displacements in the opposite cone. The contradiction proves the common localization. All arguments can be made on a single full measure event for each countable collection of starts used below.

\paragraph{Occupation and a two path estimate.} The log ratios $\ell_i^o=\log|Y_i/X|$ have Brownian part $\sigma_i\dd B$ and finite variation bounded in total up to $\tau$. Their time occupation has an absolutely continuous mean measure. To see this, on a ball containing their range solve $\Sigma:D^2\phi/2=f_0$ with zero boundary data for smooth nonnegative $f_0$. The Dirichlet $W^{2,l}$ estimate with $l>2$ and embedding give $\|\phi\|_{C^1}\le C\|f_0\|_{L^l}$. Applying It\^o's formula with jumps bounds $\E\int_0^\tau f_0(\ell_t^o)\dd t$ by the same expression. Increments at jumps cost at most the gradient bound times total jump variation. Approximation proves the claim. The fixed sign representation in log coordinates and homogeneity of $DV$ therefore imply that $DV$ is differentiable at almost every visited point in product measure.

Let us denote $\Lambda=D^2V$ at such points. The increment argument in Lemma~\ref{lift}, now applied to $Q=DV(Z)$, gives
\begin{equation}\label{gamma}
 \Gamma=\Lambda(Z)\D(Z),\qquad
 X\Lambda_{\cdot0}=-R Q-\Lambda_{\cdot y}Y .
\end{equation}
For the first equality the differentiability error divided by $\sqrt h$ tends to zero in measure by tightness of the scaled state increments. The difference of the two proposed diffusion coefficients times a standard Gaussian independent of the current information must converge to zero in measure. Its distribution under product measure is independent of $h$, giving equality. The second identity follows by scaling. The two formulas recover $\Lambda$ as a Lipschitz function of the bounded $(Z,Q,\Gamma)$ on the stopped chart, since $\diag(Y)\sigma$ is invertible there and $X$ is separated from zero.

For two such starts $z,z'$ use $\Delta$ for path differences and write
\[
 j(z,z')=V((z+z')/2)-\tfrac12(V(z)+V(z')).
\]
We claim
\begin{equation}\label{energy}
 \sup_{\zeta\le\tau}\E|\Delta Q_\zeta|^2+
 \E\int_0^\tau\big(|\Delta Z_t|^2+|\Delta\Gamma_t|^2\big)\dd t
 \le Cj(z,z')\le C'|z-z'|^2 ,
\end{equation}
where the supremum is over stopping times. The midpoint plan is admissible. Subtract the two optimal identities from its prefix inequality and use concavity of utility to obtain $\E e^{-\rho\zeta}j(Z_\zeta,Z'_\zeta)\le j(z,z')$. On the local ball
\[
 |DV(z)-DV(z')|^2\le C j(z,z'),\qquad
 |V(z)-V(z')|\le C |DV(z)-DV(z')|.
\]
For the first inequality subtract $V$ from the supporting plane at the midpoint. At each endpoint take a small fixed multiple of the negative gradient of this nonnegative $C^{1,1}$ difference as a Taylor step, using the enlarged ball. Each squared gradient is bounded by a constant times its gap. For the second inequality sandwich the value difference by its endpoint linearizations and use $DV(z)\cdot z=pV(z)$ for powers, or the constant radial pairing for log. The coefficient of the value difference left over is $1-p>0$.

These bounds control the squared marginal and value differences at all stopped dates. Applying It\^o's formula to $|\Delta Q|^2$ in \eqref{adj} and absorbing half the quadratic variation gives the bound on $\Delta\Gamma$. Since $U(I(Q_0))$ is Lipschitz on this compact range, the difference of the discounted integrated utilities has squared expectation at most $Cj(z,z')$. Applying the isometry to \eqref{mart} gives the same control on the time integral of $|\Delta(Q^\top\D)|^2$. Full rank and the positive lower bounds for $Q_i$ then control $\Delta Y$. The radial pairing and the bound away from zero for $Q_0$ control $\Delta X$. The upper Taylor bound on the initial gap proves \eqref{energy}.

\paragraph{Recovering the derivative in short time averages.} The expansion of Lemma~\ref{projected} gives
\begin{equation}\label{aexp}
 DV(z^*+h)=DV(z^*)+\Lambda^*h+o(|h|),\qquad
 \Lambda^*p_i=0\quad(i\in I)
\end{equation}
by the scale calculation in \eqref{rec}. Along a path set $G_i=-p_i\cdot Q\ge0$. From \eqref{gamma} and symmetry,
\[
 |\Lambda p_i|\le C\big(|p_i^\top\Gamma|+G_i\big).
\]
For $T<t_0$, $K_1>1$ and $\max_iG_i(0)\le T$, stop further at
\[
 \xi=T\wedge\tau\wedge\inf\{t:\max_{i\in I} G_i(t)\ge K_1 T\}.
\]
The drift and diffusion of each gap are bounded. The mean of its stopped terminal value is at most $CT$, and its square is at most $K_1 T$ times that value. The exit estimate and It\^o's formula for $G_i^2$ give
\begin{equation}\label{gapbound}
 \Prob(\xi<T)\le C/K_1+\Prob(\tau<T),\qquad
 \E\int_0^\xi\sum_{i\in I}|\Lambda p_i|^2\dd t\le C K_1 T^2.
\end{equation}

Start now at $z^*$. There is no trade at zero. Delete the accumulated dollar transfers from the account path algebraically, setting $\widehat Z=Z-\sum_i p_i A_i$. This process stays on the enlarged ball by \eqref{localization}. Bounded coefficients and right continuity at zero imply
\[
 \E|\widehat Z_\xi-z^*|^4\le CT^2,\qquad
 \E|\widehat Z_\xi-z^*-\D(z^*)B_\xi|^2=o(T).
\]
The second estimate follows by freezing the diffusion at time zero and applying the isometry. Executing the removed transfers at once takes $\widehat Z_\xi$ to $Z_\xi$ along a solvent segment. The supporting plane gap therefore satisfies
\[
 0\le V(Z_\xi)+Q_\xi\cdot(\widehat Z_\xi-Z_\xi)-V(\widehat Z_\xi)
             \le\sum_i G_i(\xi) A_i(\xi).
\]
As in the proof of \eqref{energy}, the gap bounds a fixed multiple of $|Q_\xi-DV(\widehat Z_\xi)|^2$ below. The right side has expectation $o(T)$ for fixed $K_1$, since $A_i$ is bounded and $A_i(0)=0$. Using \eqref{aexp} and the fourth moment to truncate the Taylor error gives
\[
 \E|Q_\xi-Q_0^{\rm init}-\Lambda^*\D(z^*)B_\xi|^2=o(T),
 \qquad Q_0^{\rm init}=DV(z^*).
\]
The isometry in \eqref{adj}, bounded drift and the reconstruction \eqref{gamma} imply $\E\int_0^\xi|\Lambda(Z_t)-\Lambda^*|^2\dd t=o(T)$. On the remaining part use \eqref{gapbound} and boundedness. Thus
\begin{equation}\label{mean}
 \limsup_{T\downarrow0}\frac1T\E\int_0^{T\wedge\tau}
           |\Lambda(Z_t)-\Lambda^*|^2\dd t\le C/K_1 .
\end{equation}

\paragraph{From averages to a pointwise limit.} Let $z_k$ be the strict starts in Lemma~\ref{transportlemma} and denote their paths by superscript $k$. The limiting initial state and $z^*$ have Jensen gap zero by \eqref{fiber}. Equation \eqref{energy} and reconstruction give for every fixed $T$
\[
 \E\int_0^{T\wedge\tau}|\Lambda(Z^k_t)-\Lambda(Z_t)|^2\dd t\longrightarrow0 .
\]
For a unit account direction $v_0$ perturb $z_k$ by $h v_0$. Write $U^h,V^h,F^h$ for the resulting difference quotients of $Z,Q,\Gamma$ at $z_k$. From \eqref{energy},
\begin{equation}\label{diffbound}
 \sup_{\zeta\le\tau}\E|V^h_\zeta|^2+
        \E\int_0^\tau(|U^h|^2+|F^h|^2)\dd t\le C .
\end{equation}
Let $D_0$ project along the span of the active $p_i$ onto cash and the free risky axes. Then $\Lambda^*D_0=\Lambda^*$ and all transfers disappear from the projected state difference. For $\zeta\le T\wedge\tau$ the isometry and the drift estimates in \eqref{state}, \eqref{adj} give
\[
 \E|D_0U^h_\zeta|^2\le C,\qquad
 |\E D_0U^h_\zeta-D_0v_0|+
 |\E V^h_\zeta-V^h_0|\le C\sqrt T.
\]
At fixed $k$, differentiability along almost every visited point yields
\[
 \E\int_0^\tau|V^h-\Lambda(Z^k)U^h|\dd t\longrightarrow0.
\]
To see this, note that the derivative remainder divided by the state increment norm converges to zero in measure and is bounded by Lipschitz continuity, hence tends to zero in product $L^2$. Multiply by $|U^h|$ and use \eqref{diffbound}.

Use $\xi_k$ defined as in \eqref{gapbound} for the unperturbed $k$th path. Its initial gap condition holds for all large $k$ at fixed $T$. Set
\[
 R_{k,T}=T^{-1}\E\int_0^{T\wedge\tau}|\Lambda(Z^k)-\Lambda^*|^2\dd t,
 \qquad E_{k,h,T}=\E\int_{T/2}^T\1_{\{t<\tau\}}|U^h_t|^2\dd t .
\]
Average the stopped expectation estimates at $\zeta=t\wedge\xi_k$ over $T/2<t<T$. Dropping the events $\xi_k\le t$ costs $C\sqrt{\Prob(\xi_k<T)}$ by the second moments. On the other events insert the derivative remainder and split
\[
 \Lambda(Z^k)U^h-\Lambda^*D_0U^h
   =(\Lambda(Z^k)-\Lambda^*)D_0 U^h+\Lambda(Z^k)(I-D_0)U^h.
\]
Cauchy--Schwarz bounds the first averaged term by $C\sqrt{R_{k,T}}$. The second is bounded by $C\sqrt{K_1 E_{k,h,T}}$ by \eqref{gapbound} since $I-D_0$ has range in the active span. We conclude that
\begin{align*}
 |V^h_0-\Lambda^*v_0|\le C\big(&\sqrt T+K_1^{-1/2}+\sqrt{\Prob(\tau<T)}\\
                         &+\sqrt{R_{k,T}}+\sqrt{K_1E_{k,h,T}}\big)+o_h(1).
\end{align*}
For a fixed integer $N$ average over $T=2^{-l}T_0$, $0\le l<N$. The intervals $(T/2,T)$ are disjoint, so the last average is at most $C\sqrt{K_1/N}$ by \eqref{diffbound}. First send $h\to0$ at fixed $k,N,T_0$. The time zero gradient equals the gradient before trading, and interior smoothness gives $V^h_0\to D^2V(z_k)v_0$. Take the upper limit in $k$ using the fixed time integral convergence, then send $T_0\downarrow0$ using \eqref{mean} at the finitely many scales. We obtain
\[
 \limsup_k |(D^2V(z_k)-\Lambda^*)v_0|
           \le C(K_1^{-1/2}+\sqrt{K_1/N}).
\]
Send $N$ and then $K_1$ to infinity. This proves Lemma~\ref{transportlemma}.

\subsection{Global estimates for the four trading rules}\label{lip}

A bound on the mixed derivative relative to each diagonal entry gives a direction of monotonicity that is uniform over the strict set. We prove a slightly stronger bound near a vertex. There the mixed entry can be compared with the smallest eigenvalue. This strengthening will exclude a coupled cubic at a simultaneous trade.

\paragraph{A minimized curvature.} On $\N$ let $W^o=C/\sqrt m$ and use the linear operator
\[
 \mathcal T=\A:D^2+(\F_q-y\F_m)\cdot D .
\]
Here and below $\mathcal T$ denotes the linearization in the derivatives of the unknown, with the four arguments of $\F$ treated as independent before substitution. It has bounded coefficients and is uniformly elliptic. For a fixed unit vector $e$ and $\epsilon>0$ put
\begin{equation}\label{mincurv}
 U_e=\min_v\{v^\top L v+\epsilon|v-e|^2\},\qquad
 d=\epsilon(L+\epsilon I)^{-1}e.
\end{equation}
The minimizing vector is $d$ and
$\epsilon e^\top Le/(\epsilon+L_0)\le U_e\le e^\top L e$.

\begin{lemma}\label{square}
If $y^*\in S$ and $L(y^*)e=0$, there are positive $\epsilon,c_1,c_2$ and a neighborhood of $y^*$ on whose strict part
\[
                 \mathcal T U_e\le-c_1-c_2|D_d L|^2 .
\]
At a vertex the neighborhood and constants can be chosen simultaneously for every unit vector $e$.
\end{lemma}
\begin{proof}
Use a prime for total differentiation along $d$ frozen at the point in question. With $L_{dd}=d^\top Ld$ for this calculation,
\[
 q'=Ld,\quad m'=-y\cdot Ld,\quad q''=D L_{dd},\quad
 m''=-L_{dd}-y\cdot D L_{dd}.
\]
For a function $G(y,q,m)$ write $\widehat G''$ for its second derivative with first variation $(d,Ld,-y\cdot Ld)$ and second variation $(0,0,-L_{dd})$. Write $W'= (W^o)'$ and $B'=(D_dL)W^o$. Twice differentiating \eqref{pde} with $d$ frozen gives
\begin{align*}
 \mathcal T L_{dd}={}&-2\tr((W')^\top B')-\tr((W')^\top L W')\\
 &-\tr((\widehat{W^o}'')^\top L W^o)-\widehat f'' .
\end{align*}
For the minimum in \eqref{mincurv} the first derivative is unchanged by the envelope identity. The second derivative has the additional nonpositive term $-\tr((B')^\top(L+\epsilon I)^{-1}B')$. Note that differentiating $(L+\epsilon I)d=\epsilon e$ gives $D_h d=-(L+\epsilon I)^{-1}(D_hL)d$ and $(D_hL)d=(D_dL)h$. Completing the square yields
\begin{align}
 \mathcal T U_e={}&-\tr((\widehat{W^o}'')^\top L W^o)-\widehat f''
                         +\epsilon|W'|^2\notag\\
 &-\big|(L+\epsilon I)^{-1/2}
                     \{B'+(L+\epsilon I)W'\}\big|^2 .\label{sq}
\end{align}
As $y\to y^*$ at fixed $\epsilon$, $d\to e$ and $Ld\to0$. The limiting second variation of $W^o$ is $2e(q\odot e)^\top\sigma/m^{3/2}$, killed by $L(y^*)$. The limit of $\widehat f''$ equals $R|q\odot e|_\Sigma^2/m^2>0$. The limit of $W'$ is bounded independently of $\epsilon$. First choose $\epsilon$ small and then the neighborhood so that the first line of \eqref{sq} is uniformly negative. The last square controls a positive multiple of $|D_d L|^2$ when this norm is large, since $W^o$ is uniformly invertible and $(L+\epsilon I)W'$ bounded. For smaller norms reserve half of the negative constant. At a vertex $L(y^*)=0$ and the limits are uniform in $e$ by compactness.
\end{proof}

\begin{proposition}\label{mixed}
There is $M<\infty$ with
\begin{equation}\label{mixedineq}
 |u_{12}|\le M\min(u_{11},u_{22})\quad\text{on }\R^2.
\end{equation}
In a neighborhood of each vertex there is the stronger bound
\begin{equation}\label{eig}
 |u_{12}|\le M\lambda_{\min}(D^2u).
\end{equation}
\end{proposition}
\begin{proof}
In Lemma~\ref{square} shrink the neighborhood so $|d|\ge1/2$. Complete $d/|d|$ to an orthonormal basis with a vector $b'$. Every third derivative in this basis except $D^3u[b',b',b']$ is bounded by $2|D_d L|$. Differentiating \eqref{pde} once along $b'$ gives the missing entry with coefficient $(b')^\top\A b'$ bounded below. All derivatives of the coefficients in this identity involve only bounded quantities. Hence
\begin{equation}\label{third}
 |D^3u|\le C(1+|D_d L|).
\end{equation}
This is where the two dimensional restriction enters.

Polarizing the twice differentiated equation in the proof of Lemma~\ref{square} gives $|\mathcal T u_{12}|\le C(1+|D^3u|)$. A smooth cutoff $\zeta$, supported in the neighborhood and equal to one on a smaller ball, satisfies the same bound for $\mathcal T(\zeta u_{12})$. Thus $\mathcal T(MU_e\pm\zeta u_{12})<0$ for large $M$. At every boundary point of $\N$ a price component is extremal, so its Hessian row vanishes and $u_{12}=0$. On the outer sphere the cutoff vanishes. The minimum principle therefore proves $|u_{12}|\le M e^\top L e$ on the smaller ball. Outside $\N$ the mixed entry is zero. Apply this first to $e_i$ at every point of $S$ where $u_{ii}=0$. At other points the ratio with $u_{ii}$ is locally bounded by continuity. Compactness gives \eqref{mixedineq}. At a vertex apply the uniform version for all $e$ and minimize to obtain \eqref{eig}.
\end{proof}

\paragraph{From a derivative bound to a policy.} Equation \eqref{mixedineq} implies that $u_i$ is nondecreasing along $M e_i+e_j$ and $M e_i-e_j$. At an upper endpoint propagate equality in the forward cones, and at a lower endpoint in the backward cones. The affine tails make each threshold finite. Comparing two transverse coordinates in both orders gives
\[
 |\beta_i^a(t)-\beta_i^a(t')|\le M|t-t'|,\qquad a=b,s .
\]
The two thresholds are separated because $h_i>\ell_i$ and $Du$ is Lipschitz.

If $u_i(v)$ is interior, the $i$th normal displacement is zero. If it is an endpoint, the other derivative is the derivative of the reduced function $k(v_j)$ in Lemma~\ref{projected}, including when the other price reaches an endpoint. All points of that half-line therefore belong to the same price set. Its first point in coordinate $i$ is precisely $P_i(Du(v))$ by \eqref{fiber}. This proves \eqref{clip} and the global Lipschitz bound on $\Pi$. Note that a single contact arc is continued by a constant function beyond either endpoint of the interval in the other holding. To see the interval directly, on a price edge $q_i$ fixed, $P_j$ is strictly increasing in $q_j$, by strong convexity of $-m$. Its two endpoint values are exactly the transverse coordinates of the two adjacent vertices.

\begin{proposition}\label{lipL}
The Hessian $L$ is globally Lipschitz, and $H,V\in C^{2,1}_{\loc}(\Ssol)$.
\end{proposition}
\begin{proof}
In \eqref{ext}, $\Pi,Du,m$ are Lipschitz and bounded. For $m$ use $u(\Pi)-\Pi\cdot Du$. The leading coefficient is uniformly elliptic. On a fixed neighborhood of $S$ difference quotients of the equation have bounded right-hand sides since $L$ is bounded. Interior $W^{2,l}$ estimates give $u\in W^{3,l}$ on a smaller neighborhood for every finite $l>1$, and $u\in C^{2,\alpha}$ for every $\alpha<1$ by embedding \cite{GT01}. In particular any nonnegative endpoint gap $g=\pm(u_i-a_i^*)$ satisfies an elliptic equation with bounded right side on this neighborhood.

For $y\in\N$ at small distance $r_0$ from the boundary, choose a gap zero at a closest boundary point. The inhomogeneous Harnack inequality for strong solutions \cite[Chapter~9]{GT01} on $B_{4r_0}(y)$ gives $\sup_{B_{2r_0}(y)}g\le C r_0^2$. In the strict ball $B_{r_0}(y)$ differentiate \eqref{pde}. The equation for $g$ has coefficients and right side uniformly $C^\alpha$, since only derivatives through order two occur. An interior Schauder estimate for $g(y+r_0\,\cdot)/r_0^2$ gives $|D^2g(y)|\le C$. One differentiation in the other direction recovers the remaining third derivative as in \eqref{third}. Compact interior subsets give a uniform bound on all of $\N$.

When stock $i$ is active the only possible nonzero entry is $L_{jj}$. By \eqref{ext} this entry equals $-f(\Pi,Du,m)/\A_{jj}(\Pi,Du,m)$, which is globally Lipschitz. The two possible exterior formulas agree at double contacts. Restrict to any segment. At a single contact point nearby exterior points have the same active index. At a double contact either formula gives the same bound relative to that point. For a nearby strict point use the last exterior point on the intervening segment and then the interior derivative bound. Thus each entry has uniformly bounded upper absolute difference quotient along the segment. The one dimensional Dini derivative inequality gives the global estimate. Reconstruction by \eqref{rec} and the scale equation proves the assertion for the original accounts.
\end{proof}

\subsection{Implementation and verification}\label{verification}

At a solvent endowment, solve $x=s u(y/s)$ for $s$, apply \eqref{clip} and carry out the two transfers. The function of $s$ on the right is strictly increasing with derivative $m$. After this adjustment, impose \eqref{rule} and
\begin{equation}\label{reflect}
 v_t\in S,\quad
 \int_0^T\1_{\{v_{it}>\beta_i^b(v_{jt})\}}\dd L^i_t=
 \int_0^T\1_{\{v_{it}<\beta_i^s(v_{jt})\}}\dd M^i_t=0 ,
\end{equation}
where the integrals in \eqref{reflect} omit the initial atom. The directions in normalized risky holdings are the two coordinate directions. Note that $DH$ annihilates every executed transfer.

\begin{proof}[Completion of the proof of Theorem~\ref{policy}]
Existence follows from the optimizer already constructed. At rational dates conditional optimality puts its scaled holdings at origins, and closedness of $S$ extends this to all dates and left limits. Across a value preserving jump the scale and supporting price are unchanged. Two points of $S$ with the same price coincide. We can deduce that no jumps occur after zero. Lemma~\ref{lift} gives the rate and complementary trading conditions. The occupation estimate of Section~\ref{traceapp} applies after localization to any finite horizon. The union of the four graphs has planar measure zero and its image in log ratios is null by local Lipschitz continuity of $y\mapsto(\log|y_i/u(y)|)_i$ near $S$. Thus these trades are singular with respect to calendar time.

Conversely let an adapted solution in the open cone have continuous accounts after the initial transfer, locally finite trading variation, and satisfy \eqref{state}, \eqref{rule} and \eqref{reflect}. The residual vanishes on $S$ and the transfers have zero marginal value. It\^o's formula gives
\begin{equation}\label{verified}
 \dd(e^{-\rho t}V(Z_t))=-e^{-\rho t}U(c_t)\dd t+
           e^{-\rho t}DV(Z_t)^\top\D(Z_t)\dd B_t .
\end{equation}
For $p\ne0$ the positive variable $D_t^o=e^{-\rho t}H(Z_t)^p$ has relative drift $-(m_t/A)^{p/R}$ and bounded relative diffusion. Its expected value decays exponentially since the drift is bounded above by a strictly negative constant. The stochastic exponential has finite second moments on bounded intervals. In the log case $\log H$ has bounded drift and diffusion, as the scale cancels in $\rho V-\log c$. Hence $\E|\log H_T|\le C(1+T+\sqrt T)$. The martingale in \eqref{verified} has mean zero on finite horizons, and the terminal term vanishes in $L^1$. Integration proves optimality and Theorem~\ref{finite} gives uniqueness.

Finally define $\widehat S^i=S^iQ_i/Q_0$ and $\xi^*_t=e^{-\rho t}Q_0(t)/Q_0(0)$. By \eqref{adj} the products $\xi^*S^0$ and $\xi^*\widehat S^i$ are positive local martingales. At execution the prices coincide with the corresponding ask or bid. It follows that the optimal share strategy $Y_i/S^i$ finances the same consumption in this frictionless market. Every frictionless plan with integrable predictable holdings and nonnegative marked wealth satisfies, by localization and Fatou,
\[
 \E\int_0^\infty \xi^*_t c_t\dd t\le x+\sum_i\widehat S_0^i y_i .
\]
The optimizer exhausts this budget since $Q_0=c^{-R}$ and $Q(0)\cdot z=pV(z)$ for powers or $1/\rho$ for log. The utility supporting line gives optimality even among these frictionless plans. Because the shadow prices stay in the two spreads, this proves the asserted shadow market property.
\end{proof}

\section{Regularity of the trading boundaries}\label{sec:regularity}
In this section, we prove Theorems~\ref{smooth} and \ref{market}. Throughout we assume \eqref{nd}.

\subsection{A uniform estimate for a scalar contact}\label{obapp}

This subsection records the local form needed in Sections~\ref{faces} and \ref{vertices}. Uniformity is important because the neighborhoods used there shrink as a second stock approaches its trading boundary.

\begin{lemma}\label{obstacle}
In a planar ball let $g\ge0$ be $C^{1,1}$ and
\[
               A:D^2g=f\1_{\{g>0\}}\quad\text{almost everywhere}.
\]
Assume that $A$ is symmetric uniformly elliptic and Lipschitz, $f$ is Lipschitz and bounded below by a positive constant, and the positive set is one side of a Lipschitz graph. In a smaller concentric ball the graph is $C^{1,\gamma}$ and $g$ is $C^{2,\gamma}$ up to it from the positive side, for some $\gamma>0$. In unit balls the exponent and bounds depend only on the indicated norms and lower bounds, the graph Lipschitz constant and the shrinkage factor.
\end{lemma}
\begin{proof}
We detail a freezing argument using the classical epiperimetric inequality \cite{Weiss99,FGS15}. At a graph point $x_0$ use $x=x_0+A(x_0)^{1/2}y$ and divide by $f(x_0)$. Denote the normalized function by $u^o$ and let $v_r(y)=u^o(ry)/r^2$. It and its gradient vanish at the origin. On $B_1$ the rescalings have bounded $C^{1,1}$ norm, and
\[
 \Delta v_r=(1+e_r)\1_{\{v_r>0\}},\qquad \|e_r\|_\infty\le Cr .
\]
The estimate follows directly from the Hessian bound, without changing the equation into divergence form. All normalized graphs have fixed interior and exterior cones. After rotation each is a Lipschitz graph with uniform constant, by using the transformed vertical direction.

Define, for nonnegative $v$ in the unit disk,
\[
 W(v)=\int_{B_1}(|Dv|^2+2v)-2\int_{\partial B_1}v^2,\qquad
 w(r)=W(v_r).
\]
Write $z_r$ for the degree two homogeneous extension of the boundary values of $v_r$ and $D_r=\partial_\nu v_r-2v_r$ on the circle. Differentiation under scaling and polar integration give the identities, for almost every $r$,
\begin{align}
 r w'(r)&=4[W(z_r)-W(v_r)]+\int_{\partial B_1}D_r^2,\label{weissid}\\
 r w'(r)&=2\int_{\partial B_1}D_r^2+
 2\int_{B_1}(1-\Delta v_r)(y\cdot Dv_r-2v_r).\notag
\end{align}
For the first, the radial extension has Dirichlet and linear energy $\frac14\int_{\partial B_1}(4v_r^2+|\partial_\tau v_r|^2+2v_r)$ and the boundary derivative term completes the square. The second follows by integration by parts using $r\partial_r v_r=y\cdot Dv_r-2v_r$. The last integral is $O(r)$ since both $v_r$ and $Dv_r$ vanish on the contact set. In particular $w(r)+Cr$ is nondecreasing.

We explain why the homogeneous extensions enter the neighborhood required by the epiperimetric inequality uniformly over this class. Otherwise choose a sequence of graph points, functions with the indicated bounds and radii tending to zero that violate this assertion. Their rescalings have a subsequential $C^1_{\loc}$ limit on the whole plane. The transformed graphs converge locally uniformly after fixing their vertical direction by rotations. The limiting equation is $\Delta v=\1_G$ in distributions for the limiting open side $G$, because the graphs have zero area. The function is zero off $G$ and nonnegative. Its interior zero set in $G$ has area zero by the Sobolev level set property. Note that the limit is nontrivial. The same graph compactness and equation apply on further dilations about zero at scales tending to zero or to infinity. The global Hessian bound keeps $W$ bounded at both ends. Monotonicity and the second identity in \eqref{weissid} make every such limiting dilation homogeneous of degree two. Each has an exterior cone of zeros and is nontrivial because the interior cone has positive area.

In the plane the only such homogeneous functions are $(y\cdot n)_+^2/2$ for unit $n$. In fact, on a positive angular interval the angular part $h$ solves $h''+4h=1$, with $h=h'=0$ at its starting endpoint. Its next zero is exactly $\pi$ radians away. An exterior zero cone leaves room for only one such interval. Every half plane solution has the same energy $W_0$. Thus the global limiting solution has energy $W_0$ at both ends and is itself homogeneous by \eqref{weissid}. The $C^1$ convergence on the circle implies convergence of the homogeneous extensions in $H^1(B_1)$, the desired contradiction. The argument also gives $\lim_{r\downarrow0}w(r)=W_0$ for each graph point.

For all sufficiently small $r$ the epiperimetric inequality at a half plane solution of \cite{Weiss99} in the form used in \cite[Section~4]{FGS15} gives a nonnegative competitor $h_r$ with the same trace and
\[
 W(h_r)-W_0\le (1-\kappa)(W(z_r)-W_0)
\]
for a fixed $\kappa\in(0,1)$. Its $H^1$ norm is bounded by this energy inequality and the trace bound. For any such competitor, integration by parts gives
\[
 W(h_r)-W(v_r)=\int_{B_1}|D(h_r-v_r)|^2+
          2\int_{B_1}(1-\Delta v_r)(h_r-v_r)\ge-Cr .
\]
On the contact set the last integrand is nonnegative. Substitute in the first identity of \eqref{weissid} to get
\[
 r w'(r)\ge\frac{4\kappa}{1-\kappa}(w(r)-W_0)
                       +\int_{\partial B_1}D_r^2-Cr .
\]
Integration, using also $w(r)\ge W_0-Cr$, yields $|w(r)-W_0|\le Cr^\alpha$ for any fixed $0<\alpha<\min(1,4\kappa/(1-\kappa))$. Thus $\int_0^r\|D_s\|_{L^2(\partial B_1)}^2\dd s/s\le Cr^\alpha$. By Cauchy--Schwarz on each dyadic interval and summation, $v_r$ converges on the circle in $L^2$ to one half plane profile with error $Cr^{\alpha/2}$. The uniform Lipschitz bound on the circle and radial rescaling give a uniform sup norm rate $Cr^\beta$ on the disk with some $\beta>0$.

Undoing the coordinates, at every graph point $x$ this is a uniform expansion
\[
 g(x+h)=\frac{f(x)}{2 n_x^\top A(x)n_x}(n_x\cdot h)_+^2+
                            O(|h|^{2+\beta})
\]
for a unit inward normal $n_x$. The vertical component of $n_x$ is uniformly separated from zero by the graph cones. For a second graph point $x'$ at distance $d$ the expansion gives $n_x\cdot(x'-x)\le C d^{1+\beta/2}$. To bound the opposite sign, use nondegeneracy $\sup_{B_s(x')}g\ge c s^2$. This follows by comparison of $g-c|\,\cdot-y|^2$ on its positive side in $B_{s/2}(y)$, starting at a positive $y$ arbitrarily near $x'$ and choosing $c$ so that the comparison function is subharmonic for $A:D^2$. If $n_x\cdot(x'-x)<0$, use half its absolute value as $s$. The entire ball lies in the zero half space of the profile at $x$, giving the reverse bound. The resulting two sided chord estimate proves differentiability of the graph with H\"older derivative, by using the slope of the same chord at both endpoints.

Finally let $y$ be interior at distance $d$ from a nearest graph point $x$. On $B_{d/2}(y)$ for small $d$ the profile at $x$ is its positive quadratic polynomial, by the uniform graph estimate. Subtract that polynomial and use the interior Schauder estimate after scaling by $d$. The value error is $O(d^{2+\beta})$ and the coefficient and forcing errors in the scaled H\"older norm are $O(d)$. The Hessian differs from the polynomial Hessian by $O(d^{\beta'})$ and has scaled H\"older seminorm of the same order for some $\beta'>0$. For pairs closer than $d/4$ use this interior estimate. For pairs farther apart compare with their nearest graph points and the H\"older variation of the normal and of $f,A$. This gives the stated one-sided $C^{2,\gamma}$ estimate after decreasing the common exponent.
\end{proof}

\subsection{Single contact boundaries}\label{faces}

For $x_*\in S$ with endpoint indices $I$, take $q^*=Du(x_*)$, $m_*=m(q^*)$, $L_*=L(x_*)$ and outward axes $e_i^o=\epsilon_i e_i$ as in \eqref{sdef}. Let us denote by $E_I$ the matrix of these columns. Define the derivative with the other arguments held fixed by
\[
 s_i=\partial_{e_i^o}\F(x_*,q^*,m_*,L_*),\qquad i\in I .
\]
The residual along $x_*+E_I t$, $t\ge0$, is a strictly convex quadratic, nonnegative and zero at $t=0$, by Proposition~\ref{homeo} and the translated upper tests. In particular $s_i\ge0$. At a vertex $L_*=0$, giving \eqref{sdef}.

\paragraph{A strictly positive derivative.} \begin{lemma}\label{nonzero}
At least one of the active $s_i$ is strictly positive at every $x_*$.
\end{lemma}
\begin{proof}
Suppose they all vanish. For $y$ near $x_*$ write $r'=|y-x_*|$. The only possible normal displacements are in the indicated directions, so $y-\Pi(y)=E_I t$ with $t\ge0$ and $|t|\le C r'$ by Lipschitz continuity. Apply Taylor's formula in the first argument of $\F$, from $\Pi(y)$ to $y$, with the jet $(q,m,L)$ at $y$ fixed. Equation \eqref{ext} and the assumed zero derivatives at the center give
\[
             \F(y,Du(y),m,L(y))=O((r')^2).
\]
Since $L$ is Lipschitz, expansion of the coefficients yields
\[
 \A_*:(L(y)-L_*)=\ell\cdot(y-x_*)+O((r')^2)
\]
for a fixed vector $\ell$. It follows that $L$ is differentiable at $x_*$. We give a pointwise justification. Subtract the quadratic Taylor polynomial and a cubic with this linear trace, change variables to the Laplacian, and localize the remaining Lipschitz right side $f_0=O((r')^2)$. For the second derivative of the logarithmic potential the kernel has order $-2$ with zero spherical mean. The part within $4r'$ of the center costs $O((r')^2(1+|\log r'|))$ at both points. Use cancellation and Lipschitz continuity within radius $(r')^2$ of each singularity and the quadratic bound outside. The first derivative of the kernel against $f_0$ is integrable at the center. After subtracting this linear term, the outer integral costs $O((r')^2\int_{4r'}^1 s^{-1}\dd s)$. The omitted inner linear term costs $O((r')^2)$. The local term proportional to $f_0$ is of the same order, and the harmonic remainder is smooth. This proves the differentiability claimed.

For the supporting process use the full gap $G_i=-p_i\cdot Q=\epsilon_i(Q_i-d_iQ_0)$, where $d_i=-q_i^*$ and $p_i$ is the inward transfer. Its drift in \eqref{adj}, at unit scale, is the function
\begin{equation}\label{Bdrift}
 \mathcal B_i(y)=(\rho-\alpha_i)G_i-\epsilon_i
                  \big(b_i d_i Q_0+\sigma_i\Gamma_i^\top\big),
 \quad Q=DV(u(y),y),\quad\Gamma=D^2V(u(y),y)\D .
\end{equation}
The formula for $\Gamma$ holds almost everywhere along the path by Section~\ref{traceapp}. The function on the right is defined everywhere in the chart by continuity. At an endpoint with $L e_i=0$, substitution of \eqref{rec} gives $\mathcal B_i=A\partial_{e_i^o}\F$, the derivative holding $q,m,L$ fixed. More explicitly, the diffusion row in this formula is
\[
 \Gamma_i=-A\left[(e_i-y\omega_i)^\top L C/m+R\omega_i\pi^\top\sigma\right],
 \qquad \omega_i=-q_i/m .
\]
In differentiating $C$ the extra row in direction $e_i$ disappears against $L$. The same identity holds on the entire outward orthant, where all these rows of $L$ vanish. Thus $\mathcal B(x_*)=0$ and
\[
 D\mathcal B(x_*)E_I=A J_*,\qquad
 J_*=E_I^\top\F_{yy}(x_*,q^*,m_*,L_*)E_I>0 .
\]
The derivative exists by the first part of the proof. Minimize $\lambda^\top J_*\lambda$ over the unit simplex. At a minimizer each component of $J_*\lambda$ is at least $\lambda^\top J_*\lambda>0$. Consequently $b_*=D\mathcal B(x_*)^\top\lambda$ satisfies $E_I^\top b_*>0$ componentwise.

Start the optimal portfolio at the unit origin and stop in a small chart at time $\tau$. The normalized process satisfies
\begin{equation}\label{localw}
 v_{t\wedge\tau}=x_*+W_t-E_I K_t .
\end{equation}
Here $K$ consists of the nondecreasing continuous trades in units of $H$, and $W$ starts at zero with bounded drift and diffusion $C(v,Du,m)$ before stopping. This follows by the quotient rule, since $H$ has no transfer term. Its diffusion is invertible at zero time. Differentiability and $E_I^\top b_*>0$ imply
\[
 \lambda\cdot\mathcal B(v_{t\wedge\tau})
   \le b_*\cdot W_t+\omega_*(|W_t|)|W_t|,\qquad \omega_*(r')\to0.
\]
For $|K_t|\le |W_t|$ use the Taylor error directly. Otherwise the negative linear term in $K_t$ absorbs the error on a smaller chart. We can stop also at fixed small levels of $|W|,|K|$ and $|H-1|$.

The nonnegative gap $G=\sum_i\lambda_iG_i$ starts at zero with drift $H^{-R}\lambda\cdot\mathcal B(v)$ before stopping. Replacing $H^{-R}$ by one in the linear term costs $O(t)$ in mean by the second moment bounds. The remainder is $o(\sqrt t)$ in mean by uniform integrability of $W_t/\sqrt t$. The event of prior exit costs $o(\sqrt t)$ since $\Prob(\tau\le t)\to0$. As $\E W_t=O(t)$, we obtain $\E G_{t\wedge\tau}=o(t^{3/2})$. The event
\[
 D_t=\{\tau>t,\ b_*\cdot W_t<-\sqrt t\}
\]
has probability bounded below for small $t$ by freezing the invertible diffusion at zero time. For $t\le s\le2t$, $\E[\1_{D_t} b_*\cdot W_s]\le-\sqrt t\,\Prob(D_t)+Ct$ by the martingale property. Integrating the same upper bound on the drift over this interval now gives
\[
 0\le \E[\1_{D_t}G_{2t\wedge\tau}]
       \le o(t^{3/2})-t^{3/2}\Prob(D_t),
\]
a contradiction.
\end{proof}

\paragraph{The scalar obstacle and analyticity.} In a neighborhood of a single contact choose coordinates $(t,z)$ with $t$ the outward signed holding and $z$ the other coordinate. The strict side is $t<\beta(z)$. Let $a_*$ denote the endpoint value of $u_t$ in these coordinates and $g=a_*-u_t\ge0$. Use the same letters $\A,f$ for the transformed coefficients, now viewed as functions of $(t,z,u,Du)$ after substituting $m$. On the strict side differentiation gives
\begin{equation}\label{gapob}
 \A:D^2g=F_1,\qquad F_1=(\partial_t^{\rm tot}\A):L+\partial_t^{\rm tot} f .
\end{equation}
The total derivatives include $u$ and $Du$. The right side is Lipschitz up to and across the boundary by Proposition~\ref{lipL}. At a contact it is $s_i>0$ since the active row vanishes. On the zero set $D^2g=0$ almost everywhere. Thus locally $\A:D^2g=F_1\1_{\{g>0\}}$ with $F_1$ bounded below by a positive constant. Lemma~\ref{obstacle} in Section~\ref{obapp} gives a $C^{1,\gamma}$ graph and $C^{2,\gamma}$ regularity of $g$ on the closed strict side. In particular
\begin{equation}\label{normal}
 D^2g=g_{tt}n n^\top,\qquad
 n=(1,-\beta'),\qquad g_{tt}=s_i/(n^\top\A n)>0
\end{equation}
at the boundary, by differentiating $Dg=0$ tangentially. The nonzero limiting $g_{tt}$ and the zero exterior second derivatives of $g$ exclude $C^3$ regularity of $u$ through the interface. The implicit scale equation excludes $C^3$ for $V$ there as well.

We give details for analyticity because treating $u$ in \eqref{gapob} as given analytic data on the boundary would assume part of the conclusion. The argument uses a partial Legendre transformation and localized tangential translations, following the methods of \cite{KN77,KRS17}. Write the matrix entries with coordinate subscripts. In \eqref{gapob} replace $u_{tt},u_{tz}$ by $-g_t,-g_z$ and
\[
 u_{zz}=\frac{-f+\A_{tt}g_t+2\A_{tz}g_z}{\A_{zz}} .
\]
Then $F_1$ is analytic in $(t,z,u,u_z,g,Dg)$ near the solution. By \eqref{normal} the new coordinate $s=-g_t$ is positive on the strict side sufficiently close to the graph. Invert for $t$ and define $v(s,z)=g(t,z)+st$. On a closed half rectangle,
\[
 v(0,z)=0,\quad v_s=t,\quad v_z=g_z,\quad v_{ss}=-1/g_{tt}<0,\quad
 \beta(z)=v_s(0,z).
\]
In these coordinates $v\in C^{2,\gamma}$ and
\begin{equation}\label{legendre}
 D^2g=
 \begin{pmatrix}
 -1/v_{ss}&v_{sz}/v_{ss}\\
 v_{sz}/v_{ss}&v_{zz}-v_{sz}^2/v_{ss}
 \end{pmatrix}.
\end{equation}
Center $z$ at zero. On $[0,r']\times[-r',r']$ write $U^o=u(v_s,z)$ and $P^o=u_z(v_s,z)$. The two unknown lower order quantities in \eqref{gapob} are recovered by
\begin{align}
 U^o(s,z)&=U^o(r',z)+\int_{r'}^s (a_*-v+\xi v_s)v_{ss}(\xi,z)\dd\xi,\notag\\
 P^o(s,z)&=P^o(r',z)-\int_{r'}^s v_z v_{ss}(\xi,z)\dd\xi .\label{back}
\end{align}
All integrands are evaluated at $(\xi,z)$. These identities follow by differentiating in $s$. The two top traces are analytic in $z$ by interior analyticity and the analytic inverse theorem. With the integrals held fixed, the leading matrix $B^o$ in the linearization of \eqref{gapob} after \eqref{legendre} has entries
\[
 B^o_{ss}=\frac{\A_{tt}-2\A_{tz}v_{sz}+\A_{zz}v_{sz}^2}{v_{ss}^2},
 \quad B^o_{sz}=\frac{\A_{tz}-\A_{zz}v_{sz}}{v_{ss}},
 \quad B^o_{zz}=\A_{zz}.
\]
Its determinant is $\det\A/v_{ss}^2>0$.

For precision, rescale $(s,z)=r'(S',Z')$ and choose a smooth domain obtained by rounding only the corners of the unit half rectangle, retaining every vertical segment for $|Z'|<2/3$. Translate $z$ by $\lambda\chi(z/r')$ with $\chi$ smooth, supported in $(-1/3,1/3)$ and equal to one near zero. In the transformed equation replace $z$ explicitly by $\phi_\lambda(z)=z+\lambda\chi(z/r')$ and each $z$ derivative by $(\phi_\lambda')^{-1}\partial_z$. Compose the top traces with $\phi_\lambda$. The change is independent of $s$ so it preserves the vertical integrals. Seek the transformed solution as $v+(r')^2 w(S',Z')$. Inside the integrals only, extend the perturbation to the full rectangle by first multiplying it by a cutoff in $Z'$ equal to one on $[-1/3,1/3]$ and zero outside $(-1/2,1/2)$. The actual translated perturbation is unchanged by this operation. Dirichlet data are unchanged except on the top where the translated trace of $v$ is analytic in the parameter.

Fix $0<\gamma'<\gamma$. The equation and boundary data define an analytic map near $(0,0)$ on $\R\times C^{2,\gamma'}$ into $C^{0,\gamma'}$ times the $C^{2,\gamma'}$ trace space. This follows by the Banach algebra property, the strict denominator bounds and bounded integration in \eqref{back}. Use the trace of $w$ as the boundary component. At $\lambda=0$ its linearization in $w$ is the constant elliptic Dirichlet map with matrix $B^o(0,0)$ plus a perturbation tending to zero in operator norm as $r'\to0$. Note that variation of the leading coefficients is $O((r')^\gamma)$ in the scaled norm, each lower derivative of the perturbation has a factor $r'$ or $(r')^2$, and each integral of a second derivative has the factor $r'$ from its length. Uniform ellipticity and the Dirichlet Schauder estimate give invertibility for small fixed $r'$. The analytic implicit function theorem applies. The actual translates converge to $v$ in $C^{2,\gamma'}$ and solve these equations, so local uniqueness identifies them with the analytic branch. Evaluating $v_s$ at the lower center proves analyticity of $\beta(\lambda)$ near zero.

\subsection{Two simultaneous transactions}\label{vertices}

\paragraph{The cubic expansion.} Use the outward coordinates in \eqref{sdef} at a vertex. The transformed matrix is $A_* = E^\top\A(x_*,q^*,m_*)E$. Write $U_\delta$ for the left side of \eqref{cubic} and define
\[
 P_\delta(z)=\delta^{-1} E^\top[\Pi(x_*+\delta E z)-x_*].
\]
Since $L(x_*)=0$, Proposition~\ref{lipL} gives $|D^2 U_\delta(z)|\le C|z|$, and these Hessians are equi-Lipschitz. Subtracting the linear support gives $U_\delta\ge0$ with equality on the positive quadrant. By \eqref{clip}, locally for small $\delta$,
\[
 (P_\delta)_i(z)=\min\{z_i,\beta_{i,\delta}(z_j)\}
\]
where the signed and scaled thresholds are uniformly Lipschitz and vanish at zero. Take locally uniform limits along a subsequence, writing $U_\delta\to U$ in $C^2_{\loc}$ and $\beta_{i,\delta}\to b_i^o$. The limiting function is convex. Let us define $P_i^o(z)=\min(z_i,b_i^o(z_j))$. Since $q-q^*$ and $m-m_*$ are $O(\delta^2)$ on scaled compact sets, \eqref{ext} yields
\begin{equation}\label{limit}
 A_*:D^2U=-s\cdot P^o(z).
\end{equation}

\begin{lemma}\label{sepcubic}
The limiting mixed derivative $U_{12}$ vanishes on the entire plane.
\end{lemma}
\begin{proof}
Let $\phi=U_{12}$. The estimate \eqref{eig} passes to $U$. At every point where $\phi\ne0$, on a smaller neighborhood the approximating mixed entries are nonzero. Hence both prices there are strict, since a price endpoint makes an entire Hessian row zero. In this neighborhood \eqref{limit} reads $A_*:D^2U=-s\cdot z$. Thus $\phi$ is harmonic for $A_*$ on $\{\phi\ne0\}$. By ellipticity and convexity
\[
 \{\phi\ne0\}\subset H_*:=\{z:d(z)=-s\cdot z>0\},\qquad
 |\phi|\le C d\quad\text{in }H_* .
\]
This is a half plane by Lemma~\ref{nonzero}.

Suppose that for some sign $\varepsilon$, $M=\sup_{H_*}\varepsilon\phi/d>0$. Choose a maximizing sequence $z_k$, let $t_k=|z_k|$, and rescale $U^k(z)=U(t_k z)/t_k^3$. The estimates on the Hessian and the mixed entry are invariant under this rescaling. On a subsequence $U^k\to U^\infty$ in $C^2_{\loc}$ and $z_k/t_k\to\xi$ with $|\xi|=1$. Let $\phi^k=U^k_{12}$. The functions $M d-(\varepsilon\phi^k)^+$ are nonnegative and superharmonic on $H_*$ for the constant matrix $A_*$. To see this, note that the harmonic extension of the positive part from a ball's boundary dominates it by comparison on its positive components. This property passes to the locally uniform limit.

If the limiting difference is not identically zero it is positive throughout $H_*$ by the strong minimum principle. This contradicts the maximizing ratios if $\xi$ is interior. At a boundary limit, transform the operator to the Laplacian and take a half ball centered at the transformed $\xi$. On a fixed cap of the hemisphere away from the plane the differences are bounded below uniformly by a positive constant. Compare with the harmonic function with smooth nonzero nonnegative data supported on this cap, below the bound, and zero on the rest. Odd reflection and the Hopf lemma show that this function is at least $c d$ near the center, again contradicting the maximizing ratios. It follows from these two cases that $|\phi^\infty|=M d$ on $H_*$.

The equation on the nonzero mixed set implies $|D^2U^\infty|\le C d$ on $H_*$. On a line parallel to the boundary at distance $\epsilon$, the change in gradient along a fixed segment is at most $C\epsilon$ times its length. Letting $\epsilon\downarrow0$ gives constant gradient on the boundary line, hence zero by the normalization at zero. Thus $U^\infty$ vanishes on that full line. A nonnegative convex function vanishing on a line through zero is invariant under translations along the line. For a vector $l$ on the line express $z+l$ as a convex combination of $z/(1-\lambda)$ and $l/\lambda$, send $\lambda\downarrow0$ and reverse the displacement. The Hessian consequently has rank at most one. But \eqref{eig} passes to this second limit, forcing $\phi^\infty=0$. This contradiction proves the lemma.
\end{proof}

It follows that $U(z)=U^1(z_1)+U^2(z_2)$ with $U^i(0)=(U^i)'(0)=(U^i)''(0)=0$. Each $U^j$ vanishes on $[0,\infty)$. At $z=t e_i$ with $t<0$, the $i$th projected coordinate is $t$. The transverse coordinate requires more care. Whenever $s_i>0$, \eqref{limit} on the negative $i$-axis implies
\[
 A^*_{ii}(U^i)''(t)\ge s_i|t|,\qquad t<0,
\]
because $P_j^o(t e_i)\le0$. It follows that $(U^i)'(t)<0$ for $t<0$. The approximating price is then strictly inside its endpoint for every fixed $z_i<0$, regardless of $z_j$. Therefore $P_i^o(z)=z_i$ there and $b_i^o(z_j)\ge0$ for every $z_j$. This proves the asserted zero transverse projection when its coefficient is positive. If $s_j=0$ its coordinate does not enter \eqref{limit}. Returning to both negative axes gives the exact identity
\[
 A^*_{ii}(U^i)''(t)=s_i t^- .
\]
Equation \eqref{limit} now forces $b_i^o=0$ whenever $s_i>0$, by taking $z_i>0$ and using nonnegativity of each such threshold. Integrating twice proves \eqref{cubic}. The limit is unique and the convergence of both the Hessians and the positive coefficient thresholds is local uniform without subsequence extraction. In particular, in signed coordinates each positive coefficient graph is $o(|z_j|)$ relative to the vertex.

\paragraph{Uniform estimates up to a positive vertex.} Suppose $s_1s_2>0$ at this vertex. The strict set at small radii is contained in any fixed slightly enlarged negative quadrant. After the fixed linear change reducing $A_*$ to the identity, it lies in a sector of angle strictly less than $\pi$. This uses invertibility of the transformation and the two threshold estimates just proved. For the physical mixed entry $\phi_0=u_{12}$, twice differentiating the strict equation and using Proposition~\ref{lipL} give
\[
 |\A:D^2\phi_0|\le C\ \text{in }\N,\qquad \phi_0=0\ \text{on }\partial\N
\]
near the vertex. There exists $\delta_0>0$ such that
\begin{equation}\label{wedge}
 |\phi_0(y)|\le C|y-x_*|^{1+\delta_0}.
\end{equation}
Note that in the transformed coordinates take a containing sector of angle $\omega<\pi$ with a positive angular margin and use polar angle $\varphi$ from its bisector. Choose $1<\lambda<\min(2,\mu)$ and $\mu<\pi/\omega$. The Laplacian of $r^\lambda\cos(\mu\varphi)$ is $(\lambda^2-\mu^2)r^{\lambda-2}\cos(\mu\varphi)$, uniformly negative after division by $r^{\lambda-2}$. The variable coefficients differ from the frozen ones by $O(r)$, so a large multiple dominates both signs of the equation and the outer boundary data. Comparison with both signs of $\phi_0$, using continuity at the vertex, gives \eqref{wedge} with $\delta_0=\lambda-1$.

Consider a single contact point on the $i$th boundary at distance $r$ from this vertex. There is a ball of radius $c r$ about it in which the other price is interior. In fact on the boundary in $S$ the other signed coordinate is negative and comparable to $-r$, by the threshold expansion and the constant extension on the outward side. The other gap stays strictly positive on a ball of this radius by \eqref{cubic}. After scaling space by $r$ and the gap by $r^2$, Lemma~\ref{obstacle} applies with uniform constants. The right side of \eqref{gapob} stays bounded below by positivity at the vertex, the graph has a uniform Lipschitz bound, and the $C^{1,1}$ norms of the scaled gaps are bounded because $g=Dg=0$ at the center. Thus $\beta'$ is uniformly $C^\gamma$ in the scaled variable, and $g_{tt}$ in \eqref{normal} is bounded below.

In these coordinates the scaled transverse derivative of the gap is, up to sign, $\phi_0/r$, with sup norm $O(r^{\delta_0})$. Along the inward coordinate segment of scaled length $h$ ending at the boundary, a one-sided difference quotient estimates the mixed second derivative of the scaled gap by $C(r^{\delta_0}/h+h^\gamma)$. Taking $h=r^{\delta_0/(1+\gamma)}$ and using \eqref{normal} yields
\[
 |\beta'(z)|\le C r^\nu,\qquad \nu=\delta_0\gamma/(1+\gamma)>0 .
\]
For two points at distance $d'\ll r$ on this arc, the derivative difference is bounded by
$C\min\{r^\nu,(d'/r)^\gamma\}\le C(d')^{\nu\gamma/(\nu+\gamma)}$.
For comparable or larger separations use the decay at the vertex directly. The continuation of the graph is constant on the other side. A finite cover of the compact portions of the four arcs, together with the constant tails, proves the global $C^{1,\eta}$ assertion in Theorem~\ref{smooth}. Each graph has derivative zero at its junction. The two incident arcs have distinct tangent axes, so these statements do not assert differentiability of the entire perimeter.

\paragraph{A necessary condition for separation.} The signs of all accounts are constant on $S$ by connectedness and \eqref{nd}. At each vertex the vector $\Sigma(\pi-w)$ has the componentwise outward signs, with zeros permitted. For arbitrary $v\in\R^2$, choose the vertex signs to agree with $\Sigma^{-1}v$. Then $v^\top(\pi-w)\ge0$. Separation of convex sets implies that $w$ lies in the convex hull of the four vertex portfolios in supporting price weights. It follows that $w_0w_1w_2\ne0$ and all three signs agree with their frictionless counterparts. Together with Section~\ref{small} this gives a characterization for sufficiently small spreads when $\rho>p g_M$. At fixed positive spreads our primitive tests are sufficient conditions.

\subsection{A market test for differentiable thresholds}\label{test}

The coefficients in \eqref{sdef} involve the unknown portfolio at a vertex. We next use a hypothetical zero coefficient to reduce the test to one scalar and the primitive market parameters. The argument retains the reflection of the stock whose coefficient is positive. Suppressing that reflection changes the sign test.

\paragraph{A necessary stopping inequality.} At a vertex suppose $s_i=0<s_j$. Let
\begin{align}
 U_l&=(e_l-\pi)^\top\sigma,\quad T_l=\epsilon_l\pi_l U_l,\quad
 h_j^o=\epsilon_j(\Sigma\pi-b/R)_j>0,\notag\\
 k&=-\epsilon_i\epsilon_j\Sigma_{ij}
     -\frac{2\epsilon_i(\Sigma_{ij}-b_i/R)h_j^o}{|U_j|^2},\notag\\
 c_*^o&=\frac{k|T_j|}{\Sigma_{ii}|T_i|},\qquad
 \varrho=-\frac{T_iT_j^\top}{|T_i||T_j|}.\label{testcoefs}
\end{align}
The matrix of rows $T_l$ is $E\diag(d)C(x_*,q^*,m_*)/m_*$, hence invertible. Note that $|\varrho|<1$.

\begin{proposition}\label{stop}
A necessary condition for $s_i=0<s_j$ is
\begin{equation}\label{necessary}
 c_*^o\ge d_*^3,\qquad d_*\in(1,2),\qquad
                   d_*^3-3d_*-2\varrho=0 .
\end{equation}
\end{proposition}
\begin{proof}
Use $z_l=\epsilon_l(y_l-x_{*l})$ and $\xi_l=d_l z_l/m_*$ for holdings near the vertex. For $y\in S$, \eqref{cubic} and the threshold limit in Section~\ref{vertices} imply
\begin{align*}
 q-q^*&=O(|z|^2),\qquad m-m_*=O(|z|^2),\quad z_j^+=o(|z|),\\
 L(y)&=\frac{s_j}{A^*_{jj}}z_j^- e_j e_j^\top+o(|z|),
 \qquad L(y)e_i=o(|z|).
\end{align*}
For the full gap $G_i$ in \eqref{Bdrift}, comparison of the displayed diffusion row there with the derivative of \eqref{coeff} gives
\[
 \mathcal B_i(y)/A=\partial_{e_i^o}\F(y,q,m,L)
                     +O(|q_i-q_i^*|+|Le_i|).
\]
Note that the only extra terms are the gap in the zeroth order pairing and the $i$th row term from differentiating $C$. The spatial Hessian of $f$ at fixed $q^*,m_*$ is $R\diag(d)\Sigma\diag(d)/m_*^2$ and
\[
 \partial_{e_i^o}\log\A_{jj}
   =-\frac{2\epsilon_i d_i}{m_*}
       \frac{\Sigma_{ij}-(\Sigma\pi)_i}{|U_j|^2}
       \quad\text{at the vertex}.
\]
Using $(\Sigma\pi)_i=b_i/R$ and $s_j=Rd_j h_j^o/m_*$ thus gives the expansion
\begin{equation}\label{expansion}
 \frac{m_*\mathcal B_i(y)}{A R d_i}
       =\Sigma_{ii}\xi_i+k\xi_j^-+o(|\xi|),\qquad y\in S .
\end{equation}

Start at the vertex. In the stopped chart \eqref{localw}, multiply by $E\diag(d)/m_*$ and denote the driving part by $W^o$ and the nondecreasing regulators by $D_l^o$. Thus $\xi=W^o-D^o$. We record an estimate to justify the scaling at an a priori possibly flat face. On the support of $\dd D_i^o$ the Lipschitz graph gives $|\xi_i|\le M|\xi_j|$, with the scale factors absorbed into $M$. On the support of $\dd D_j^o$ the positive coefficient gives $|\xi_j|\le\epsilon|\xi_i|$ in a sufficiently small chart. By taking the last point of increase, with a zero bound when there is no increase, we have
\[
 D_i^o(t)\le\sup_{s\le t}|W_i^o(s)|+M\sup_{s\le t}|\xi_j(s)|,\quad
 D_j^o(t)\le\sup_{s\le t}|W_j^o(s)|+\epsilon\sup_{s\le t}|\xi_i(s)|.
\]
Take $\epsilon M<1/2$ and absorb terms. All running suprema of the displacement and regulators are bounded by a constant times $\sup_{s\le t}|W^o(s)|$. Their moments of order $l\ge2$ are therefore $O(t^{l/2})$ for $t\le1$. Stop at the exit from the chart, including fixed scale bounds around one.

Rescale time by $\delta^2$ and divide displacements by $\delta$. On each fixed bounded time interval the scaled driver equals $X_l(t)=T_l B^\delta_t$ up to an error vanishing in the $L^2$ supremum norm, where $B^\delta_t=\delta^{-1}B_{\delta^2t}$. This follows by the isometry, maximal inequality and continuity of the diffusion at inception. The exit probability tends to zero. Moreover
\[
 \delta^{-1}D_j^o(\delta^2 t)=\max_{s\le t}X_j(s)+o_{L^2}(1)
\]
uniformly in time. In fact, the positive part of the scaled $\xi_j$ vanishes in this norm since $z_j^+=o(|z|)$ on $S$. On the support of the regulator the absolute scaled coordinate vanishes as well. Both statements follow by truncating the scaled suprema and using the moment estimates of order four. Monotonicity gives the lower bound by the running maximum, and the last increase gives the upper bound.

For any bounded Brownian stopping rule $\tau'$ apply the rule to $B^\delta$ and stop also on exit. The nonnegative gap $G_i$ starts at zero, so its expected integrated drift is nonnegative. Substitute \eqref{expansion}, multiply by $m_*/(A R d_i\delta^3)$ and let $\delta\downarrow0$. The extra scale factor $H^{-R}$ tends to one on the shrinking time interval, and the remainder tends to zero in integrated mean by the fourth moment estimate. Dropping the nonpositive term in $D_i^o$ gives, for a fixed Brownian motion $B$,
\begin{equation}\label{brown}
 0\le \E\int_0^{\tau'} (X_t+c_*^o b_t^o)\dd t,\quad
 X_t=T_iB_t/|T_i|,\quad
 b_t^o=\big(\max_{s\le t}T_jB_s-T_jB_t\big)/|T_j| .
\end{equation}
The process $b^o$ is Brownian motion reflected normally at zero, with Brownian correlation $\varrho$ with $X$.

We finish with an explicit family of stopping rules. The polynomial
\[
 P(x,b')=-x^3+3x(b')^2-2\varrho(b')^3
\]
is harmonic for $(\partial_{xx}+2\varrho\partial_{xb'}+\partial_{b'b'})/2$ and has $P_{b'}(x,0)=0$. Its zero line $x=-d_* b'$ bounds a region $x<-d_* b'$ where $P>0$. The root is unique in $(1,2)$ by monotonicity. Let $\tau_*=\inf\{t\ge1:X_t\ge-d_* b_t^o\}$ and $\theta_T=\tau_*\wedge T$ for $T>1$. The event $D=\{X_1<-d_* b_1^o\}$ has positive probability, by the nondegenerate independent component of $X$ conditional on the second driver. If $\E\tau_*^{3/2}<\infty$, the stopped cubic would have integrable supremum by the Brownian maximal inequalities. Optional sampling on $D$ would equate a strictly positive expectation at time one with zero at exit. We can deduce that $\E\theta_T^{3/2}\to\infty$. The reverse martingale maximal inequality followed by Doob's inequality gives $\E|X_{\theta_T}|^3\to\infty$. It\^o's formula gives
\[
 3\E\int_0^{\theta_T}(X_t+c_*^o b_t^o)\dd t
    =\E[X_{\theta_T}^3+c_*^o(b_{\theta_T}^o)^3].
\]
On $D$ the integrand on the right is bounded above by
$-(1-(c_*^o)^+/d_*^3)|X_{\theta_T}|^3$. On the complement the stop is one. If $c_*^o<d_*^3$ the right side tends to $-\infty$, contradicting \eqref{brown}.
\end{proof}

\paragraph{Eliminating the unknown portfolio.} Let $\tau_j^2=\Sigma_{jj}-\Sigma_{ij}^2/\Sigma_{ii}$. A candidate with $s_i=0<s_j$ necessarily has
\begin{equation}\label{oned}
 \pi_j=w_j+\delta,\qquad
 \pi_i=w_i-\frac{\Sigma_{ij}}{\Sigma_{ii}}\delta,\qquad
 0<\epsilon_j\delta\le B_*/\tau_j,\qquad
 h_j^o=\tau_j^2|\delta| .
\end{equation}
These follow from the vanishing first residual derivative, the sign of the second, and \eqref{ell}. Use any performance bound $B_*$ in Section~\ref{small}. Candidates with account signs inconsistent with $w$ are excluded. If \eqref{necessary} fails throughout the remaining intervals for both orderings and both outward signs, every vertex has two strictly positive coefficients.

For example, suppose $\rho>p g_M$, the three frictionless weights are nonzero and, for both ordered pairs,
\[
 |\Sigma_{ij}|\,|w_j|\,|e_j-w|_\Sigma
    <\Sigma_{ii}|w_i|\,|e_i-w|_\Sigma .
\]
For sufficiently small positive costs the four graph derivatives are H\"older continuous. Note that the feasible plans of Section~\ref{small} give $B_*\to0$ and \eqref{nd}. In \eqref{oned} the candidate portfolios converge uniformly to $w$. The limsup of $c_*^o$ is strictly below one by the displayed inequality, contradicting \eqref{necessary}. Diagonal covariance satisfies this test automatically.

\begin{proof}[Completion of the proof of Theorem~\ref{market}]
Section~\ref{familystep} gives \eqref{nd} and positivity of the three accounts after trading. In \eqref{oned} the bank bound is $B_*^2=2\sigma_*^2(1+\theta)a^2$. By symmetry of the investment opportunities the two orderings lead to the same candidate intervals, even when the costs differ. Section~\ref{bern} shows, by an integer polynomial calculation over the full intervals, that \eqref{necessary} fails for all four sign pairs. By Lemma~\ref{nonzero} at least one coefficient is positive at each vertex. Both must therefore be positive. Section~\ref{vertices} completes the proof.
\end{proof}

\subsection{An exact check over the market family}\label{bern}

Here we detail the polynomial certificate in Theorem~\ref{market}. This calculation uses no approximate solution of the Bellman equation. Divide covariance and $b/R$ by $\sigma_*^2$. Write $i'= \epsilon_i$, $j'=\epsilon_j$ and $v=|\delta|/a$ in \eqref{oned}. Let
\[
 X=1-j'\theta v,\quad T=1+j'v,\quad x=aX,\quad t=aT .
\]
The two portfolio fractions are $x,t$. If $j'=-1$ then $0\le v\le1$ by positivity. For $j'=1$ the bank bound gives $0\le v\le\sqrt{2/(1-\theta)}$. Define the polynomials
\begin{align*}
 C&=(1-x)^2+t^2-2\theta t(1-x),\\
 D&=(1-t)^2+x^2-2\theta x(1-t),\\
 P&=(1-x-t)(\theta-x-t)-2(1-\theta)xt,\\
 N&=-i'j'\theta D+2i'[(1+\theta)a-\theta](1-\theta^2)av,\qquad L=TN.
\end{align*}
The first two are the normalized squared lengths of $U_i,U_j$ and $P$ is their normalized inner product. In the candidate region $X,C,D>0$ and
\[
 \varrho=-i'j'P/\sqrt{CD},\qquad c_*^o=L/(X\sqrt{CD}).
\]
A box is certified whenever one of the following polynomials has the indicated sign throughout it.
\begin{align*}
 F_0&=-L\ge0,\qquad F_1=X^2CD-L^2>0,\\
 F_2&=27LX^2CD-(L+2i'j'XP)^3>0 .
\end{align*}
The first test gives $c_*^o\le0$ and the second gives $|c_*^o|<1$. If the third holds and $c_*^o\ge1$, it gives $(c_*^o-2\varrho)^3<27c_*^o$. Therefore $c_*^o-3(c_*^o)^{1/3}<2\varrho$. Monotonicity of $d^3-3d$ for $d\ge1$ contradicts \eqref{necessary}.

To specify a reproducible finite proof, use the following five starting intervals for $\theta$, each crossed with $[0,1/4]$ in $a$ and $[0,v_{\max}]$ in $v$. For $j'=-1$ use $v_{\max}=1$ throughout. For $j'=1$ use the following rational upper bounds.
\[
\begin{array}{c|ccccc}
 \theta&[-2/5,0]&[0,1/5]&[1/5,7/25]&[7/25,8/25]&[8/25,2/5]\\ \hline
 v_{\max}&17/12&8/5&5/3&7/4&11/6
\end{array}
\]
Each upper bound squared times one minus the right endpoint is at least two. For a polynomial variable $z$ of degree $n$ on $[l/B,u/B]$, with integer endpoints after taking the least common denominator $B$, transform each power by
\[
 z^k\ \mapsto\ B^{n-k}(l+u q)^k(1+q)^{n-k}.
\]
Use separate indeterminates for the three variables. This is substitution $z=(l+u q)/(B(1+q))$ followed by multiplication by a positive denominator. Nonnegative coefficients imply nonnegativity on the closed box. Strict positivity of all coefficients, including leading and constant coefficients in each variable, implies positivity also at the endpoints. This is the elementary positivity test in the Bernstein basis.

Test $F_0,F_1,F_2$ in order, accepting the first successful coefficient test, using weak signs only for $F_0$. If none succeeds, bisect at the rational midpoint in coordinate $k\bmod 3$ at depth $k$, with order $(\theta,a,v)$ starting at depth zero, and repeat in each child. The resulting counts are shown below. The accompanying \texttt{certify.py} expands the polynomials with integer coefficients and applies the transformation by integer matrix multiplication. It stops with an error if a box remains undecided beyond depth 24.
\begin{center}
\begin{tabular}{ccrrrr}
\toprule
$i'$ & $j'$ & $F_0$ & $F_1$ & $F_2$ & Maximum depth\\
\midrule
$-$&$-$&4&1&0&0\\
$-$&$+$&4&29&25&8\\
$+$&$-$&0&5&0&0\\
$+$&$+$&19&17&5&8\\
\bottomrule
\end{tabular}
\end{center}
All 109 terminal boxes are decided by these signs. The rational enlargement includes redundant points, including $a=0$ for polynomial evaluation. The division by $a$ and the financial claim use only $a>0$. Since the actual candidate is in a certified box, this proves the algebraic exclusion used in Theorem~\ref{market}.

\section{Conclusion}\label{sec:conclusion}
In this paper, we have studied the optimal consumption and investment problem of an agent who trades two correlated stocks with proportional transaction costs. Two spreads make the direction and size of the first adjustment a joint decision. We have shown that a supporting price identifies the portfolio at which transfers end and that, on a unit utility level, the same construction gives four scalar trading rules. Separation of the normalized cash and stock holdings from zero yields globally Lipschitz rules and locally Lipschitz second derivatives of the value function, and a cubic limit determines the behavior of the individual thresholds at a simultaneous trade. For the family of markets in \eqref{family}, a stopping argument and a finite polynomial check establish positive coefficients at all four vertices for arbitrary unequal spreads. Numerically, a change in the second spread can turn a sale of the first stock into inaction even when the discounted expenditure on trading the first stock hardly changes, and a large no-trade region need not predict a large utility loss.

Our results have two limitations. The general separation and vertex tests give sufficient market conditions and do not classify all finite markets with two risky stocks. The numerical losses are discrete approximations, and the algebraic accuracy of the solver is distinct from an error bound for the continuous time problem. A classification of the markets in which \eqref{nd} holds, error bounds for the numerical scheme and the extension to more than two costly stocks would be interesting topics for future research.

\paragraph{Data availability.} No external data were used in this study.

\paragraph{Use of generative AI.} The authors used Codex (OpenAI, Astra~6.3) and Claude \mbox{(Anthropic, Fable 5.2)} to review mathematical arguments and assist with language editing and \mbox{\LaTeX{} formatting}.

{\small\bibliographystyle{siam}
\bibliography{references}}
\end{document}